\documentclass[12pt,reqno,letterpaper]{amsart}
\usepackage{amsmath,amssymb,mathtools}
\usepackage[letterpaper,left=1.21in,right=1.21in,top=1.00in,bottom=1.00in,footskip=31pt]{geometry}
\usepackage{microtype,xcolor}
\definecolor{paperblue}{RGB}{25,68,123}
\definecolor{papergreen}{RGB}{0,109,98}
\usepackage[pagebackref=true,colorlinks=true,linkcolor=paperblue,
 citecolor=papergreen,urlcolor=paperblue,bookmarksnumbered=true,bookmarksdepth=3]{hyperref}
\hypersetup{pdftitle={Sharp Weak Endpoint Estimates for Rough Product Singular Integrals and Their Maximal Truncations},
 pdfauthor={Shaoyong He and Weitao Hu},
 pdfkeywords={Rough singular integrals, product spaces, independent maximal truncations, weak endpoint estimates, limiting weak-type behavior}}
\allowdisplaybreaks[2]
\newcommand{\backheading}[1]{\par\addvspace{1.25\baselineskip}%
 \noindent{\large\bfseries #1}\par\nobreak\smallskip}
\makeatletter
\renewcommand{\@bibtitlestyle}{\backheading{\refname}}
\AtBeginDocument{\def\@biblabel#1{#1.}}
\makeatother
\newtheorem{theorem}{Theorem}[section]
\newtheorem{corollary}[theorem]{Corollary}
\newtheorem{lemma}[theorem]{Lemma}
\newtheorem{proposition}[theorem]{Proposition}
\numberwithin{equation}{section}
\newcommand{\R}{\mathbb R}
\newcommand{\Z}{\mathbb Z}
\newcommand{\sph}{\mathbb S}
\newcommand{\ii}{\mathbf 1}
\newcommand{\supp}{\operatorname{supp}}
\newcommand{\av}{\operatorname{avg}}
\newcommand{\cQ}{\mathcal Q}
\newcommand{\cA}{\mathcal A}
\newcommand{\eps}{\varepsilon}
\newcommand{\dmu}{\,d\mu_k}
\newcommand{\ds}{\,d\sigma}
\newcommand{\norm}[1]{\left\lVert #1\right\rVert}
\newcommand{\emailaddress}[1]{\href{mailto:#1}{#1}}
\theoremstyle{remark}
\newtheorem{remark}[theorem]{Remark}
\newcommand{\papertitle}{Sharp Weak Endpoint Estimates for Rough Product\\
 Singular Integrals and Their Maximal Truncations}
\begin{document}
\thispagestyle{plain}
\begingroup
\centering
{\LARGE\papertitle\par}
\vspace{4pt}
{\large Jiecheng Chen,  Shaoyong He and Weitao Hu}
\vspace{5pt}
{\small
\par}
\endgroup
\vspace{7pt}

\noindent\textbf{Abstract.}
Let $\Omega\in L(\log L)^2(\sph^{n-1}\times\sph^{m-1})$
have mean zero in each variable. We consider the homogeneous
product singular integral
\begin{equation*}
T_\Omega f(x,y)
=\operatorname{p.v.}\iint_{\mathbb{R}^n\times\mathbb{R}^m}
\frac{\Omega(u',v')}{|u|^n|v|^m}
f(x-u,y-v)\,du\,dv.
\end{equation*}
For every $\lambda>0$, we establish the weak endpoint estimate
\begin{align*}
&\big|\{(x,y)\in\mathbb R^n\times\mathbb R^m:
|Tf(x,y)|>\lambda\}\big|\\
&\leq C_\Omega
\iint_{\mathbb R^n\times\mathbb R^m}
\frac{|f(x,y)|}{\lambda}
\left(1+\log^+\frac{|f(x,y)|}{\lambda}\right)\,dx\,dy,
\end{align*}
where $T$ denotes either $T_\Omega$ or its associated maximal
truncation $T_\Omega^*$. 
The logarithmic exponents in the assumptions on $\Omega$   are sharp.
 We also derive exact limiting distribution
formulas for both operators. In particular, neither operator is
of weak type $(1,1)$ unless $\Omega$ vanishes almost everywhere.
The proof combines a block decomposition of $\Omega$ with
localized distributional estimates and microlocal analysis.
A key step is to assign ranks to dyadic rectangles according
to strict inclusion in both coordinates. This enables us to
separate the two truncation conditions while retaining the
cancellation needed for the square function estimates.



\section{Introduction}
This paper is concerned with endpoint estimates for rough
homogeneous singular integrals and their maximal truncations
on product spaces. In the one-parameter setting, a central
problem is to determine the optimal integrability conditions
on the angular kernel that guarantee the weak-type $(1,1)$
boundedness of the associated singular integral. A natural
question is whether the same conditions suffice for its
maximal truncation.
The passage to the product setting introduces additional
difficulties. As illustrated by the double Hilbert transform
\cite[(1.2)]{CLLP}, the weak-type $(1,1)$ estimate may fail
even for smooth angular kernels, and an additional logarithmic
factor is necessary in the endpoint estimate. In the case of
maximal truncations, one must further account for the independent
variation of the two truncation parameters.

\subsection{From one parameter to two}
Let $d\geq2$ and let $\Omega$ be a homogeneous function of degree zero on
$\mathbb R^d\setminus\{0\}$ such that
$\Omega\in L^1(\mathbb S^{d-1})$ and
\begin{equation}\label{eq:cancellation}
\int_{\mathbb S^{d-1}}\Omega(\theta)\,d\sigma(\theta)=0.
\end{equation}
The associated maximal truncation is defined by
\begin{equation}\label{eq:maximal-truncation}
T_\Omega^*f(x)
=\sup_{\varepsilon>0}
\left|\int_{|x-y|>\varepsilon}
\frac{\Omega(x-y)}{|x-y|^d}f(y)\,dy\right|.
\end{equation}

In the one-parameter setting, Calder\'on and Zygmund
\cite{CZ52,CZ56} established the $L^p$ boundedness of $T_\Omega$
for $1<p<\infty$ under the assumption that
$\Omega\in L\log L(\mathbb S^{d-1})$.
Connett \cite{Connett} and Ricci and Weiss \cite{RW}
extended this result to $\Omega\in H^1(\mathbb S^{d-1})$.
Further developments include the Fourier-transform method of
Duoandikoetxea and Rubio de Francia \cite{1986} and the estimates
for maximal truncations obtained by Grafakos and Stefanov \cite{gs1}.
The endpoint theory is more subtle.
Following the work of Christ \cite{Christ}, Hofmann \cite{Hof}
and Christ and Rubio de Francia \cite{CR}, Seeger \cite{See}
proved in 1996 that $T_\Omega$ is of weak type $(1,1)$
in all dimensions $d\geq2$ whenever
$\Omega\in L\log L(\mathbb S^{d-1})$.
Tao \cite{Tao} subsequently extended this result to
homogeneous groups.

Analogous $L^p$ estimates for the maximal truncation $T_\Omega^*$
were obtained by Calder\'on and Zygmund \cite{CZ56} for
$\Omega\in L\log L(\mathbb S^{d-1})$ and by Fan and Pan
\cite{FP} for
$\Omega\in H^1(\mathbb S^{d-1})$.
At the endpoint, Honz\'ik \cite{Honzik} obtained a local weak
$L(\log\log L)^{2+\eps}$ estimate for $T_\Omega^*$ for every
$\eps>0$, provided that $\Omega\in L^\infty(\mathbb S^{d-1})$.
Bhojak and Mohanty \cite{BM} improved this result by establishing
a weak $L\log\log L$ estimate under the weaker assumption that
$\Omega\in L\log L(\mathbb S^{d-1})$.
More recently, Lai \cite[Theorem~1.1]{Lai} proved that
$T_\Omega^*$ is of weak type $(1,1)$ provided that
$\Omega\in L\log L(\mathbb S^{d-1})$.

The endpoint behavior of $T_\Omega$ depends strongly on
the assumptions on $\Omega$. Y.~Chen, Wang and Wu \cite{CWW} established the weak-type $(1,1)$
estimate for $T_\Omega$ provided that
$\Omega\in B_q^{0,0}(\mathbb S^{d-1})$ for some $q>1$.
In contrast, Lai and Mi \cite{LM} showed that
$\Omega\in H^1(\mathbb S^{d-1})$ does not suffice for the
weak-type $(1,1)$ boundedness of $T_\Omega$ in any dimension
$d\geq2$.
In the plane, J.~Chen, Fan, Wang and Zheng \cite{CFWZ}
constructed a real even counterexample and obtained a weak $L\log L$ estimate
for the maximal truncation with $H^1$ angular kernels.

On the other hand, product singular integral operators on
$\mathbb R^m\times\mathbb R^n$ arise naturally in connection
with the two-parameter dilations
\[
(x_1,x_2)\mapsto(\delta_1x_1,\delta_2x_2),
\qquad \delta_1,\delta_2>0.
\]
A typical example is the double Hilbert transform studied by
C.~Fefferman \cite{CF}.
Compared with the one-parameter setting, the presence of
independent dilations leads to additional difficulties in
establishing endpoint estimates.
Even in the two-parameter setting, an additional logarithmic
factor appears in the distributional estimate for the strong
maximal function, as shown by Jessen, Marcinkiewicz and Zygmund
\cite{JMZ} and later by C\'ordoba and R.~Fefferman \cite{CoF}
via a geometric argument.
The foundations of product singular integral theory were laid
by Chang and R.~Fefferman \cite{ChangF,ChangFD} through their
work on product Hardy spaces, R.~Fefferman and Stein \cite{FS}
on convolution singular integrals, and Journ\'e \cite{Journe}
through his operator-valued approach.
These works provided a general framework for studying product
singular integral operators with kernels satisfying regularity
conditions in each variable.
Subsequently, Han, Li and Lin \cite{HLL} established criteria
for $L^2$ boundedness and endpoint estimates on products of
spaces of homogeneous type.

\subsection{Rough singular integrals on product spaces}
In the homogeneous convolution setting, one can ask how far the
regularity assumptions on the angular variables can be relaxed.
We use the notation of J.~Chen, Fan, W.~Hu and Wang
\cite[(1.1)--(1.2)]{CFHW}. Let $n,m\ge2$. On
$\sph^{n-1}\times\sph^{m-1}$ we use the product measure
$d\sigma=d\sigma_n\,d\sigma_m$, where $\sigma_d$ is normalized
surface measure on $\sph^{d-1}$. Let $\Omega\in L^1(\sph^{n-1}\times\sph^{m-1})$ satisfy
the separate cancellation conditions

\begin{equation}\label{can}
 \begin{aligned}
 \int_{\sph^{n-1}}\Omega(\theta,\phi)\ds_n(\theta)&=0
    &&\text{for a.e. }\phi\in\sph^{m-1},\\
 \int_{\sph^{m-1}}\Omega(\theta,\phi)\ds_m(\phi)&=0
    &&\text{for a.e. }\theta\in\sph^{n-1}.
 \end{aligned}
\end{equation}
For $z\ne0$ put $z'=z/|z|$. With $\eps,\delta>0$, define
\begin{equation}\label{op}
 T_{\eps,\delta}f(x,y)=
 \iint_{\substack{|u|>\eps\\ |v|>\delta}}
 f(x-u,y-v)\frac{\Omega(u',v')}{|u|^n|v|^m}\,du\,dv .
\end{equation}
We study the two operators
\begin{equation}\label{mxop}
 T_\Omega f=\lim_{\eps,\delta\to 0}T_{\eps,\delta}f,\qquad
 T_\Omega^* f=\sup_{\eps,\delta>0}|T_{\eps,\delta}f|.
\end{equation}
The radii vary independently in both expressions. For
$f\in C_c^\infty$ the limit
exists by \eqref{can}. Subtraction in each variable of radius less
than one gives a first difference when one radius is small and a mixed
difference of size $O_f(|u||v|)$ when both are small.

For $T_\Omega$, Duoandikoetxea \cite[Corollary~1]{Duo} proved in
1986 that $\Omega\in L^q(\sph^{n-1}\times\sph^{m-1})$ for some $q>1$, together with
\eqref{can}, gives boundedness for every $1<p<\infty$. In the 1990s,
Jiang and Lu \cite{JL} established $L^2$ bounds under a block space
condition, and Fan, Guo and Pan \cite[Theorem~1]{FGP} obtained the
full $L^p$ range under the product block space condition $B_q^{0,1}$,
$q>1$. Al-Qassem and Pan \cite[Theorem~B]{AP} subsequently treated
the maximal truncation under this hypothesis. See also the account
of M.~Wang's work in \cite[Introduction, reference~{[61]}]{CFHW}.

A second line of work concerned logarithmic integrability. In 2000 and 2001, respectively, G.~Hu,
Ma and Sun \cite[Theorem~1]{HMS} and J.~Chen \cite{Chen} proved
strong $L^p$ bounds for $1<p<\infty$ assuming
$\Omega\in L(\log L)^2(\sph^{n-1}\times\sph^{m-1})$ and \eqref{can}. The result of
\cite{HMS} also allows a bounded radial factor. In 2006, Al-Salman,
Al-Qassem and Pan \cite{AAP} treated the singular integral and its
maximal truncation and established the optimality of the exponent
$2$ within the logarithmic scale for the strong theory. More recently,
J.~Chen, Fan, W.~Hu and Wang \cite[Theorem~1.1]{CFHW} proved the
full range of strong $L^p$ bounds for both operators under the product
Hardy space condition $\Omega\in H^1(\sph^{n-1}\times\sph^{m-1})$ and \eqref{can}.
A separate question is what control of the distribution function
is possible at $p=1$ under the logarithmic hypothesis.

\subsection{From local estimates to the global endpoint}
For product singular integrals with regular kernels, R.~Fefferman
and Stein \cite{FS} and R.~Fefferman \cite{RF} obtained a local
weak $L\log L$ estimate, with both the input and the level set
restricted to a fixed product of cubes. On the whole space the
dependence on $\lambda$ changes. For the double Hilbert transform
of the indicator of the unit square, the level-set measure grows
like $\lambda^{-1}\log(1/\lambda)$ as $\lambda\to 0$,
as observed by Cowling, Lee, Li and Pipher \cite[(1.2)]{CLLP}.
This example rules out the classical weak $(1,1)$ estimate and
explains why the level must enter the logarithm in a global bound.

Cowling, Lee, Li and Pipher \cite[Theorems~1.1 and~5.1]{CLLP}
established a global weak $L\log L$ estimate for double Riesz
transforms on products of stratified Lie groups. Han, Lee, Li
and Wick \cite[Theorem~1.2]{HLLW} obtained the same distributional
form for flag singular integrals. There is a geometric difficulty in
applying the latter theorem to \eqref{op}. The size condition in
\cite[Definition~1.1]{HLLW} bounds the kernel by
$C(|u|+|v|)^{-n}|v|^{-m}$. For a kernel as in \eqref{op}, fixing
the directions and letting $|u|/|v|\to0$ would force $\Omega$ to
vanish. Nagel, Ricci and Stein \cite{NRS} related regular product
kernels to sums of flag kernels associated with different flags.
He and Chen \cite{HC} proved a corresponding decomposition for
local product kernels. The regularity away from the singular sets
used in these decompositions is unavailable for a general
$L(\log L)^2$ angular function.

Li, Liang, Wick and Wu \cite[Theorem~1.4]{LLWW} recently proved
a global $L\log L$ distribution estimate for Journ\'e-type
Calder\'on--Zygmund operators on products of two spaces of homogeneous
type. Their theorem applies under regularity assumptions on the
product kernel. The angular condition in \cite{AAP} permits
discontinuities in both variables, and the independent supremum
in \eqref{mxop} poses an additional question even after one has
controlled the principal value.

A complementary way to identify the endpoint is to determine the
leading term of the level-set measure as $\lambda\to 0$.
For one-parameter homogeneous singular integrals and nonnegative
$L^1$ inputs, Janakiraman \cite{Jan} computed the limit of $\lambda$
times the level-set measure under an angular continuity condition.
Ding and Lai \cite{DL} obtained the formula under the $L^1$-Dini
condition. Qin, Wu and Xue \cite[Theorem~1.1(i)]{QWX} treated rough
$L\log L$ kernels. See also Qin, Wu, Xue, Yang and Zhang \cite{QWXYZ}
for related results on rough operators. For the strong maximal
function in the plane, the limit theorem of Qin, Wu and Xue
\cite{QWXstrong} involves the factor $\lambda/\log(1/\lambda)$
as $\lambda\to 0$.

We ask whether the angular condition $L(\log L)^2$ from the strong
theory suffices at the global endpoint for \emph{both} operators
in \eqref{mxop}. A second question is how the two free truncation
radii affect the leading term of the distribution when the input
changes sign.

\subsection{Main results}
For $\alpha\ge0$ put $\Phi_\alpha(0)=0$ and
\[
 \Phi_\alpha(t)=t(1+\log^+t)^\alpha\quad(t>0),\qquad
 \Phi=\Phi_1,\qquad \log^+t=\max\{\log t,0\}.
\]
All logarithms are natural unless a base is indicated. Write
$L(\log L)^\alpha(\sph^{n-1}\times\sph^{m-1})$ for the class defined by
$\int_{\sph^{n-1}\times\sph^{m-1}}\Phi_\alpha(|\Omega|)\ds<\infty$, and set
\[
 B_\Omega=\inf\left\{b>0:\int_{\sph^{n-1}\times\sph^{m-1}}\Phi_2(|\Omega|/b)\ds\le1\right\}.
\]
Write $\kappa_{n,m}=|\sph^{n-1}|\,|\sph^{m-1}|$ for the product of the
ordinary surface areas. For $\lambda>0$ put
\[
 D_f(\lambda)=|\{|T_\Omega f|>\lambda\}|,\qquad
 D_f^*(\lambda)=|\{T_\Omega^*f>\lambda\}|.
\]
Here and below these level sets are taken in the entire space
$\R^n\times\R^m$.

\pdfbookmark[3]{Theorem 1.1. Joint endpoint estimate}{joint-thm}
\begin{theorem}[Joint endpoint estimate]\label{mainmax}
Let $n,m\ge2$. Suppose that $\Omega\in L(\log L)^2(\sph^{n-1}\times\sph^{m-1})$
satisfies \eqref{can}. For every $f$ with $\int_{\R^{n+m}}\Phi(|f|)<\infty$,
the joint limit defining $T_\Omega f$ exists almost everywhere and
for every $\lambda>0$,
\begin{equation}\label{mxtarget}
 D_f(\lambda)\le D_f^*(\lambda)
 \le C_{n,m}\int_{\R^{n+m}}\Phi\left(\frac{B_\Omega |f(x,y)|}{\lambda}\right)\,dx\,dy .
\end{equation}
On the intersection with $L^2$ the resulting principal value agrees
with the $L^2$ operator.
\end{theorem}

The phrase weak type $(L\log L,L^1)$ will always refer to the
distribution inequality \eqref{mxtarget}. The position of $\lambda$
inside $\Phi$ is essential. In particular, the conclusion does
not imply that $T_\Omega f$ belongs to $L^{1,\infty}$ for each
test function. The following formulas quantify this distinction.

The two truncation radii in \eqref{mxop} can cut through the support
of the input even when both observation radii are large. The limiting
cuts are half-spaces. For $f\in L^1(\R^{n+m})$ put
\[
 H_f(\theta,\phi)=
 \sup_{a,b\in\R}
 \left|\iint_{\substack{\theta\cdot z<a\\ \phi\cdot w<b}}
                  f(z,w)\,dz\,dw\right|.
\]
Continuity in the thresholds permits restriction to rational $a,b$.
In particular $H_f$ is measurable and
$|\int f|\le H_f\le\|f\|_1$.

\pdfbookmark[3]{Theorem 1.2. Limiting distributions}{limits-thm}
\begin{theorem}[Limiting distributions]\label{mxlimit}
Let $\Omega\in L^1(\sph^{n-1}\times\sph^{m-1})$ satisfy \eqref{can}.
For every $f\in C_c^\infty(\R^{n+m})$,
\begin{align}
 \lim_{\lambda\to 0}\frac{\lambda D_f(\lambda)}{\log(1/\lambda)}
 &=\frac{\kappa_{n,m}}{nm}\|\Omega\|_1
       \left|\int_{\R^{n+m}} f\right|,\label{pvexact}\\
 \lim_{\lambda\to 0}\frac{\lambda D_f^*(\lambda)}{\log(1/\lambda)}
 &=\frac{\kappa_{n,m}}{nm}
   \int_{\sph^{n-1}\times\sph^{m-1}}|\Omega|H_f\ds .\label{mxexact}
\end{align}
If $B_\Omega<\infty$, both identities hold for every $f$ with
$\int\Phi(|f|)<\infty$.
\end{theorem}

For $f\ge0$ the two limits agree since $H_f=\|f\|_1$. For signed
inputs the second limit can be positive even when $\int f=0$.

\pdfbookmark[3]{Corollary 1.3. Failure of weak type (1,1)}{weak-cor}
\begin{corollary}[Failure of weak type $(1,1)$ and input sharpness]\label{necess}
For every nonzero integrable kernel satisfying \eqref{can}, neither
operator in \eqref{mxop} is of weak type $(1,1)$. In fact, for every
nonzero $f\in C_c^\infty$ we have $T_\Omega^*f\notin L^{1,\infty}$,
and $T_\Omega f\notin L^{1,\infty}$ whenever $\int f\ne0$.
If a nondecreasing $\Psi$ with $\Psi(0)=0$ satisfies
$D_f(\lambda)\le C_\Omega\int\Psi(|f|/\lambda)$ for all test functions
and positive levels, then $\Psi(t)\gtrsim_\Omega t\log t$ for all
large $t$. The same necessity holds for $D_f^*$.
\end{corollary}

Thus every nonzero kernel requires at least one logarithm on the
input. We next show that the power two on the angular kernel is
also optimal within the scale $L(\log L)^\alpha$.

\pdfbookmark[3]{Theorem 1.4. Angular sharpness}{sharp-thm}
\begin{theorem}[Sharpness of the angular exponent]\label{optimal}
For each $n,m\ge2$ there is a single real kernel
$\Omega\in\bigcap_{0\le\alpha<2}L(\log L)^\alpha(\sph^{n-1}\times\sph^{m-1})$,
even in each variable and satisfying \eqref{can}, for which no
finite constant $C_\Omega$ makes
\begin{equation}\label{notweak}
 D_f(\lambda)\le C_\Omega\int_{\R^{n+m}}\Phi(|f|/\lambda)\,dx\,dy
\end{equation}
valid for all $f\in C_c^\infty(\R^{n+m})$ and $\lambda>0$.
The assertion remains true with $D_f^*$ in place of $D_f$.
\end{theorem}

\subsection{Main ideas of the proof}
There are two obstacles to iterating a one-parameter endpoint theorem.
The angular variables of $\Omega$ can be coupled. Even for a tensor
kernel, knowing $|B_\delta f|\le B^*f$ does not justify
$|A_\eps B_\delta f|\le A^*(B^*f)$, since $A_\eps$ integrates against
a signed kernel. In particular, a radius chosen at $(x,y)$ must stay
fixed while an integration in $x$ visits other points.

We decompose $\Omega$ into cancelling blocks of weights $\beta_k/k^2$,
with $\sum_k\beta_k\lesssim1$ after normalization, as in \eqref{blocks}. An angular probability
measure adapted to each block controls its rows without any assumption
on the essential supremum of the row integrals of $\Omega$.
In Section~\ref{outer-section} the outer operator admits a distribution
bound localized on arbitrary sets in one spatial variable. In
Section~\ref{sec:inner} the inner operators supply a single integrable
density for that bound, uniformly over the truncations. This permits a
comparison on a ball in Section~\ref{xs-section} with the second
radius fixed. It handles every term for which at least one family of
annuli has been smoothed in space.

For the remaining term we combine microlocal cancellation in the
spirit of Seeger \cite{See} with an ordering argument motivated by
the one-parameter maximal estimates of Lai \cite{Lai} and Bhojak and
Shrivastava \cite{BS}. Rectangles through a point need not form a
chain. In Section~\ref{bm-section}, we assign a rank by strict
containment in \emph{both} coordinates. Identity \eqref{bm-prefix}
then expresses the two simultaneous tail conditions by a rank bound
and one-coordinate conditions. This preserves the cancellation
needed for square estimates.

Sections~\ref{uni-sec}--\ref{runs} separate the Haar coefficients
according to the two stopping conditions. The increments of
$(1+v)\log(1+v)-v$ control the square estimates with just one
logarithm on the input. For short ranges in both coordinates we
count pairs of residue classes in \eqref{ag-short}. This costs
$O(k^2)$, precisely the factor allowed by the angular hypothesis.
In the mixed ranges, the order of integration in \eqref{rn-array}
keeps the selectors out of the martingale differences.
Section~\ref{completion} sums the estimates and proves joint
convergence. Finally, Section~\ref{sec:limit} identifies the limiting
half-spaces and proves both sharpness assertions. The limit detects
the input exponent. To test the angular exponent we concentrate
the kernel on pairs of equatorial belts and use cutoff plane waves.

We write $A\lesssim B$ if $A\le CB$, where $C$ may depend on the
dimensions and fixed smooth cutoffs. Further dependencies are indicated
by subscripts. We write $A\asymp B$ when both inequalities hold, and
$\av_Q h=|Q|^{-1}\int_Q h$. We use the Fourier transform with phase
$e^{-iz\cdot\xi}$ and the standard inversion, Plancherel and interpolation
theorems as in \cite{Grafakos}. Throughout the proof $M_x,M_y$ are the Hardy--Littlewood maximal
operators in the indicated variables.

\section{Preliminaries}\label{full}
In Sections~\ref{full}--\ref{completion} we work with the normalized
angular measures. Thus in polar coordinates the operators carry an
implicit factor $\kappa_{n,m}^{-1}$, restored at the end of the proof.
We first take $f\in C_c^\infty$, $B_\Omega\le1$, and level one.
The kernels and inputs may be complex. Estimates at any other fixed
positive level follow by scaling and the inequality
$\Phi(at)\lesssim_a\Phi(t)$ for $a>0$.
\subsection{Cancelling angular blocks}
Suppose first that $\int_{\sph^{n-1}\times\sph^{m-1}}\Phi_2(|\Omega|)\ds\le1$. Let
$Y_1=\Omega\ii_{\{|\Omega|\le2\}}$ and
$Y_k=\Omega\ii_{\{2^{k-1}<|\Omega|\le2^k\}}$ for $k\ge2$. With $P_\theta,P_\phi$
denoting angular averaging, put
\[
 c_k=\|Y_k\|_1+2^{-k},\qquad
 W_k=c_k^{-1}(I-P_\theta)(I-P_\phi)Y_k,\qquad
 \beta_k=k^2c_k .
\]
Then
\begin{equation}\label{blocks}
 \Omega=\sum_{k\ge1}\frac{\beta_k}{k^2}W_k,\quad
 \sum_{k\ge1}\beta_k\lesssim1,\quad
 \|W_k\|_1\le4,\qquad \|W_k\|_\infty\le 4\cdot 2^{2k}.
\end{equation}
Indeed, $\sum_k k^2\|Y_k\|_1\lesssim\int_{\sph^{n-1}\times\sph^{m-1}}\Phi_2(|\Omega|)\ds$
and $c_k\ge 2^{-k}$. The two mean-zero projections have norm at most
two on both $L^1$ and $L^\infty$. The series converges in $L^1$ by \eqref{can},
and each $W_k$ satisfies \eqref{can}. Define
\[
 w_k(\theta)=\frac{1+\int|W_k(\theta,\phi)|\ds_m(\phi)}{1+\|W_k\|_1},
 \qquad d\mu_k=w_k\,d\sigma_n,\qquad
 a_k(\theta,\phi)=\frac{W_k(\theta,\phi)}{w_k(\theta)}.
\]
For a fixed dimensional constant $C_0$, enlarged when needed, we have
\begin{equation}\label{row}
 \mu_k(\sph^{n-1})=1,\quad 1/5\le w_k\le 2^{C_0k},\quad
 \int|a_k(\theta,\phi)|\ds_m(\phi)\le5,\quad |a_k|\le 2^{C_0k}.
\end{equation}
The $\phi$ average of $a_k$ vanishes, and $\int a_k(\theta,\phi)\dmu(\theta)=0$.

Choose nonnegative $\eta,\chi\in C_c^\infty((0,\infty))$ with
$\supp\eta\subset(1/2,2)$, $\sum_{j\in\Z}\eta(2^{-j}r)=1$ for $r>0$,
$\supp\chi\subset(1/4,4)$ and $\chi\ge1$ on $[1/2,2]$.
Fix an integer $D\ge6$ to be chosen in Section~\ref{completion}.
Take nonnegative smooth functions $\psi,\varphi$ of integral one
supported in the unit balls of $\R^n,\R^m$, respectively. We use
\[
 h_{j,k}=2^{j-Dk},\qquad
 \psi_h(u)=h^{-n}\psi(u/h),\qquad \varphi_h(v)=h^{-m}\varphi(v/h).
\]
The finite angular index set $\mathcal K\subset\{1,2,\ldots\}$
and the finite annular ranges used below are arbitrary.
All bounds are independent of these finite sets.
\subsection{Uniform control of a localized smooth factor}
In dimension $d\ge2$ call $b$ an atom here if it has mean zero, is
supported in a cap of radius $0<h\le 1/4$ and satisfies
\[
 \|b\|_\infty\le C h^{-(d-1)},\qquad
 \operatorname{Lip}(b)\le C h^{-d}.
\]
We also allow global mean-zero functions with bounded Lipschitz norm.
All constants in this definition are fixed. For a local atom, rotate its
center to $e_1$ and use $L(z_1,z')=(z_1,hz')$ in the integration variable.
The transformed kernel is
\[
 |z|^{-d} \widetilde b(z/|z|),\qquad
 \widetilde b(\nu)=h^{d-1}|L\nu|^{-d}b(L\nu/|L\nu|).
\]
On its support $\nu_1\gtrsim1$, hence $|L\nu|\asymp1$. On a slightly
larger cap of this fixed size the derivative of $\nu\mapsto L\nu/|L\nu|$
in tangent directions is $O(h)$, as is seen in coordinates $\nu'/\nu_1$.
Thus $\widetilde b$ has uniformly bounded Lipschitz norm. Its integral
vanishes by a change of variables in a shell $1<|Lz|<2$, whose
radial logarithmic length is $\log 2$ in every direction.
The cutoff $|Lz|>\delta$ differs from $|z|>\delta$ on the support
only at $|z|\asymp\delta$. Its error is bounded by a constant times
the ordinary maximal function in the new coordinates. The same
observation applies to smooth radial cutoffs which differ from a
sharp cutoff only on a comparable annulus.

We use the classical smooth singular integral bounds and the
Hardy--Littlewood maximal theorem \cite{Stein}. For the usual smooth-kernel
principal value $B$ and maximal truncation $B^*$ in these coordinates,
the Cotlar inequality is
\begin{equation}\label{cot}
 B^*v\lesssim Mv+M_q(Bv),\qquad
 M_q w=(M(|w|^q))^{1/q},\quad 0<q<1.
\end{equation}
Indeed, split $v$ on and off twice the truncation ball. Throughout
the concentric half ball the value of $B$ on the outside part differs
from the truncated value at the center by $O(Mv)$, by summing the
kernel differences on annuli. The $q$-mean of $B$ on the inside part
is $O_q(Mv)$ there by weak type $(1,1)$ and layer cake. This proves
\eqref{cot}. In particular, the maximal operators for our atoms
have norm $O(p)$ on $L^{p'}$ for $p\ge2$, by weak type $(1,1)$,
the $L^2$ bound and interpolation. These conclusions also apply to
the adjoints of measurable linearizations on $L^p$.

\subsection{A distribution estimate for a composition}
A composition $UV$ of two sublinear operators of weak type $(1,1)$ and strong type $(2,2)$
has distribution controlled by $\int\Phi(|f|/\lambda)$. At level one
the splitting of $v=Vf$ gives the bound
$\int_{|v|\le1}|v|^2+\int_{|v|>1}|v|$ up to constants.
For the first integral use weak type $(1,1)$ and for the second integrate
\[
 |\{|v|>t\}|\lesssim t^{-1}\int_{|f|>t}|f|
                 +t^{-2}\int_{|f|\le t}|f|^2,\qquad t\ge1 .
\]

Scaling proves the assertion. This applies in particular to $M_xM_y$.

\subsection{A microlocal estimate with spatial smoothing}
We give the version of the microlocal argument of \cite{See}
needed for overlapping cubes and annuli with spatial smoothing.
The letter $\eta$ in the next two lemmas can denote any fixed
smooth radial cutoff supported in a compact subinterval of $(0,\infty)$.
\begin{lemma}\label{bm-micro}
Let $d\ge2$, $s\ge1$ and $R_C=2^s\ell(C)$ for each cube $C$ in a
finite indexed family in $\R^d$. Allow repetitions. Suppose that
$b_C(z,\omega)$ is supported in $C$ in the spatial variable, has
spatial integral zero for almost every $\omega$, and satisfies
$|b_C(z,\omega)|\le A_C(z)$ with $A_C$ integrable and supported in $C$.
For a fixed smooth annular cutoff $\eta$ let
\[
 \cA_R b(w)=\int_{\sph^{d-1}}\int_0^\infty
 \eta(u/R)b(w-u\omega,\omega)\frac{du}{u}\,d\sigma_d(\omega).
\]
Let $\psi$ be smooth, supported in the unit ball and of integral one,
and write $\psi_h(w)=h^{-d}\psi(w/h)$. For $0<\rho\le1$ let
$L_C$ be the identity, convolution with $\psi_{\rho R_C}$, or
the difference of these two operators. Uniformly in $\rho$,
\begin{equation}\label{bm-micro-eq}
 \left\|\sum_C L_C\cA_{R_C}b_C\right\|_2
 \lesssim 2^{-cs}\left\|\sum_C(\av_C A_C)\ii_C\right\|_2
\end{equation}
for some $c>0$ depending only on $d$. The estimate holds for
functions with values in a finite-dimensional Hilbert space,
with the norm in place of the modulus and with no dimension loss.
\end{lemma}

\begin{proof}
Put $A=\sum_C(\av_C A_C)\ii_C$ and let $z_C$
be the center of $C$. For $N>d$, duality with the ordinary maximal
function gives
\begin{equation}\label{bm-radial}
 \left\|\sum_C R_C^{-d}(1+|\,\cdot-z_C|/R_C)^{-N}
                   \int A_C\right\|_2\lesssim_N\|A\|_2 .
\end{equation}
Indeed, in the pairing against $h$, the average against each rescaled
weight is at most $C_N\inf_C M h$. The same estimate holds with
$A$ restricted to any subfamily in both sums. This argument does
not require disjointness. For vector-valued inputs take norms
in the pointwise majorizations and use Hilbert space Plancherel
in the frequency estimates below. This argument also gives the bound for bounded $s$
by taking absolute values.

By linearity treat the original and smoothed expressions separately.
Write $\delta=2^{-s/(8d)}$. If $\rho>\delta$, the smoothed expression
has the bound $C2^{-s}\rho^{-1}\|A\|_2$. In fact spatial cancellation
allows us to subtract the mollifier translated from $z_C$ in place of
$z$. Integrating the absolute gradient over the annulus in $u\omega$
costs at most $C R_C^{-d}(\rho R_C)^{-1}$. The translation distance
is $O(\ell(C))$, and the result follows from \eqref{bm-radial}.

We may therefore treat the original expression and the smoothing
with $\rho\le\delta$ together. Partition the sphere into sets inside
caps of radius $\delta$ about a maximal $\delta$-separated family of
centers $\nu$. Write $S_\nu$ for the sum in \eqref{bm-micro-eq}
restricted to one such set. The corresponding tube estimate is
\[
 \|S_\nu\|_2\lesssim\delta^{d-1}\|A\|_2 .
\]
To see this, the endpoints emanating from $C$ are in a box of length
$O(R_C)$ along $\nu$ and transverse widths $O(\delta R_C)$,
even after a translation of length $\rho R_C$. The absolute density
of the annular measure, also after smoothing, is $O(R_C^{-d})$.
Enlarge the box by a fixed factor to center it at any point of $C$.
The resulting pairing is bounded by
$C\delta^{d-1}\int A M_\nu h$, with $M_\nu$ the maximal function
over boxes of this fixed shape. A linear change of variables gives
its uniform $L^2$ bound.

Let $P_\nu$ have multiplier $\chi_0(\xi'\cdot\nu/\delta)$, where
$\chi_0$ is smooth, equal to one on $[-2,2]$ and zero off $[-4,4]$.
There are $O(\delta^{1-d})$ caps and the frequency overlap is
$O(\delta^{2-d})$ by the measure of a spherical belt. Plancherel
therefore bounds $\|\sum_\nu P_\nu S_\nu\|_2$ by
$C\delta^{1/2}\|A\|_2$.

For $I-P_\nu$ split each summand at frequency $2^L/R_C$,
$L=\lfloor s/2\rfloor$, using a smooth low pass.
In the low part, spatial cancellation allows us to subtract the
low pass kernel translated from $z_C$. Its gradient has size
$O_N(h_C^{-d-1}(1+|\cdot|/h_C)^{-N})$, $h_C=2^{-L}R_C$.
Integration over the full annulus and \eqref{bm-radial} give a bound
$C2^{L-s}\|A\|_2$ before $I-P_\nu$, per cap. Extra convolutions by
$\psi_{\rho R_C}$ preserve the majorant in \eqref{bm-radial} up to
a fixed constant. Summing the caps costs $O(\delta^{1-d})$.

For a high frequency piece $|R_C\xi|\asymp2^q$, $q>L$,
put $\zeta=R_C\xi$. Before any extra smoothing, the multiplier in a
fixed direction $\omega$ of the cap is
\[
 (1-\chi_0(\zeta'\cdot\nu/\delta))\,
 \varrho(2^{-q}\zeta)\,\widehat{\gamma}(\zeta\cdot\omega),
 \qquad \gamma(u)=\eta(u)/u ,
\]
where $\varrho$ is a smooth annular cutoff and $\gamma$ is extended
by zero. On the relevant support $|\zeta\cdot\omega|\gtrsim
\delta2^q$. Rapid decay of $\widehat\gamma$ bounds all derivatives
through order $d+2$ by $C_N(\delta2^q)^{-N}$ for arbitrary $N$.
Integration by parts in the inverse transform bounds the kernel by
\[
 C_N R_C^{-d}2^{qd}(\delta2^q)^{-N}
                  (1+|\cdot|/R_C)^{-d-1}.
\]
Again the extra smoothing preserves this bound. Integrate over
the disjoint angular sets and apply \eqref{bm-radial}. The cost
$\sum_{q>L}2^{qd}(\delta2^q)^{-N}$ decays exponentially in $s$ for
$N>2d$. So do $\delta^{1/2}$ and $\delta^{1-d}2^{L-s}$. This proves
\eqref{bm-micro-eq}.
\end{proof}

\subsection{Maximal tails outside the stopping cubes}
We adapt the ordering by inclusion used in the one-parameter
maximal theory \cite{Lai,BS} to the estimate just proved.
\begin{lemma}\label{tailmicro}
Let $\cQ$ be disjoint dyadic cubes in $\R^d$, $d\ge2$, with $\sum_Q|Q|<\infty$.
Suppose $b_Q(z,\omega)$ is supported in $Q$ in $z$, has integral
zero in $z$ for almost every $\omega$, and satisfies
$|b_Q(z,\omega)|\le A_Q(z)$ with $\av_Q A_Q\le L$. For integers
$s\ge1$, put $R_Q=2^s\ell(Q)$ and $u_Q=L_Q\cA_{R_Q}b_Q$, with
$L_Q$ as in Lemma~\ref{bm-micro}. For some $c>0$,
\[
 \left\|\sup_{N\in\Z}\left|
 \sum_{Q:\,2^s\ell(Q)\ge2^N}u_Q
 \right|\right\|_2
 \lesssim 2^{-cs}L\left(\sum_Q|Q|\right)^{1/2}.
\]
\end{lemma}

\begin{proof}
First take a finite family. The support of $u_Q$ lies in a
fixed multiple of the cube concentric with $Q$ of side $R_Q$,
and $\|u_Q\|_\infty\lesssim L|Q|R_Q^{-d}$ by the radial size
bound, also after convolution.
Enclose $Q$ and $\supp u_Q$ in a dyadic cube $R_Q$ of side
$2^{s+C_d}\ell(Q)$ in one of finitely many grids. Indeed, at
generation $h$ use the grids with cubes
$2^h([0,1)^d+z+(-1)^h a/3)$, $z\in\Z^d$, $a\in\{0,1,2\}^d$.
For $C_d$ large the required set has width less than one third
of this side in each coordinate. Work in one grid at a time.

Count distinct $R_Q$ only once. The depth of $R$ is the number
of these cubes containing $R$, including $R$ itself. Put
$H=2^{(d+2)s}$. The cubes $Q$ of depth greater than $H$ lie
in $\{\sum_R\ii_R>H\}$, so their total volume is at most
$H^{-1}\sum_R|R|\lesssim 2^{-2s}\sum_Q|Q|$. For any subfamily
$\mathcal D$, the pointwise bound
$|u_Q|\lesssim L|Q|\ii_{R_Q}/|R_Q|$ gives
\[
 \left\|\sum_{Q\in\mathcal D}|u_Q|\right\|_2
 \lesssim L\left(\sum_{Q\in\mathcal D}|Q|\right)^{1/2}
\]
by duality with the dyadic maximal function on the disjoint $Q$.
This disposes of the deeper cubes.

Group the remaining terms by the depth of $R_Q$. At each point the contributing
$R_Q$ form a chain, so a tail in scale is a prefix in depth.
Decompose each prefix of $\{1,\ldots,H\}$ into at most one dyadic
interval of each length. For a fixed length bound the selected
sum by the square root of the sum of squares over all intervals of
that length. Applying Lemma~\ref{bm-micro} to the subfamily for
each interval and adding the squared bounds gives an $L^2$ norm
at most $C2^{-c_0s}L(\sum_Q|Q|)^{1/2}$. The $1+\log_2 H$ lengths
cost only $O(1+s)$, absorbed by reducing $c_0$. The absolute sum
estimate above gives convergence for countable families.
\end{proof}
A difference of two tails gives the same estimate for the supremum
over intervals of annular indices, including single annuli.

\section{A localized estimate for the outer integration}\label{outer-section}

\subsection{The angular projection and the families of annuli}
We work in the first variable, regarding $y$ as a parameter.
The result with the variables interchanged will also be used.
For a function $G(x,y,\theta)$ define
\[
 \bar G(x,y)=\int G(x,y,\theta)\dmu(\theta),\qquad
 \Pi_kG(x,y,\theta)=w_k(\theta)G(x,y,\theta)-\bar G(x,y).
\]
Thus $\Pi_kG$ projects the density $w_kG$ onto mean-zero functions
in $d\sigma_n$. The subtraction ensures cancellation even after
splitting the input according to its size. Put
\begin{align*}
 V_{k,j}^{\rm ann}G(x,y)
 &=\int_{\sph^{n-1}}\int_0^\infty\eta(2^{-j}r)
 (\Pi_kG)(x-r\theta,y,\theta)\frac{dr}{r}\ds_n(\theta),\\
 S_{k,j}G&=\psi_{h_{j,k}}*_x V_{k,j}^{\rm ann}G .
\end{align*}
Write $V_{k,N}$ and $S_{k,N}^{\rm tail}$ for the respective sums over
$j\ge N$, and $V_k$ and $S_k$ for the full sums. The sums are taken in
$L^2$, as justified below.

For $\rho=\eta$ or $\chi$ we also use the positive annuli
\[
 B_{k,j}^{\rho}G(x,y)=\int_{\sph^{n-1}}\int_0^\infty
 \rho(2^{-j}r)G(x-r\theta,y,\theta)\frac{dr}{r}\dmu(\theta).
\]
We allow $B_{k,j}^{\rho}$ itself or its convolution in $x$ with
$\psi_{h_{j,k}}$ or $\widetilde\psi_{h_{j,k}}$, writing $B_{k,j}$
for any one of these choices. Here $\widetilde\psi$ is a nonnegative
smooth function supported in the ball of radius three and at least
$1+\|\psi\|_{C^1}$ on the ball of radius two, with the same dilation
convention as $\psi$. In particular, for a fixed integer $C_3\ge10$ set
\begin{equation}\label{outer-positive}
 W_{k,N}^+=B_{k,N}^{\chi},\qquad
 A_{k,j}=\widetilde\psi_{h_{j,k}}*_x B_{k,j}^{\eta},\qquad
 A_k^*G=\sup_N\sum_{j=N}^{N+Dk+C_3} A_{k,j}|G|.
\end{equation}

For each $k$, let $\mathcal M_k G$ be any of
\begin{equation}\label{outer-families}
 \sup_I\left|\sum_{j\in I}V_{k,j}^{\rm ann}G\right|,\qquad
 \sup_I\left|\sum_{j\in I}S_{k,j}G\right|,\qquad
 \sup_{|I|\le C_D k}\sum_{j\in I} B_{k,j}|G|,
\end{equation}
where $I$ ranges over finite intervals of integers and $C_D$ is a
fixed constant large enough to include \eqref{outer-positive}.
In particular the signed maxima dominate the tails and full sums in
absolute value. The choices of intervals may vary with $k$ and the
output point.

\subsection{Estimates for the adjoints}
\begin{lemma}\label{momentlemma}
On each $y$ slice let $L_k$ be a measurable linearization of any
operator in \eqref{outer-families}, divided by $k$. This means that
we select an interval at each output point, apply the corresponding
linear sum to the input and allow an output factor of modulus at most
one. For $2\le p<\infty$,
\begin{equation}\label{linmoment}
 \|L_k^*h\|_{L^p(dx\,d\mu_k)}
 \lesssim (p+p^2/k)\|h\|_{L^p(dx)} .
\end{equation}
For the smoothed signed sums and the positive windows the factor
can be replaced by $p$.
\end{lemma}

\begin{proof}
We suppress $y$ and first restrict the annular indices to a finite
range. For the positive sums, fix $\theta$. Without smoothing, every
annulus is bounded on absolute values by a constant times the line
maximal function in direction $\theta$. With smoothing at scale
$h_{j,k}$, the kernel is supported in a centered box with axis
$\theta$, length $O(2^j)$ and transverse widths $O(h_{j,k})$.
Its density is $O(2^{-j}h_{j,k}^{1-n})$, since the interval of radii
in the convolution at a given point has length $O(h_{j,k})$.
These boxes are dilates of one box for fixed $k,\theta$. Fubini in
the first case and a linear change of variables in the second give
$L^{p'}$ maximal bounds $O(p)$, where $p'=p/(p-1)$.
The window length is at most $C_D k$. Divide by $k$, integrate in
the probability $\mu_k$ and use duality to get the asserted estimate.

For the unsmoothed signed sums, resolve the angular measure
$\delta_\theta-d\sigma_n$ into differences of smooth probabilities.
Take $p_{0,\theta}=1$ and, for $\ell\ge1$, let $p_{\ell,\theta}$
be a smooth probability density with respect to $\sigma_n$ supported
on $|\omega-\theta|\le 2^{-\ell-3}$, obtained by normalizing a fixed
smooth radial bump in the rescaled chordal distance. Write
$b_{\ell,\theta}=p_{\ell,\theta}-p_{\ell-1,\theta}$.
These are atoms as in Section~\ref{full}, with the first one global.
The angular resolution is valid because for every continuous $v$
\[
 \int (\Pi_kG)(\omega)v(\omega)\ds_n(\omega)
 =\int G(\theta)\left[v(\theta)-\int v\ds_n\right]\dmu(\theta).
\]
For $G$ smooth and finitely many annuli one applies the resolution
to the translated input in the integration direction, keeping its
angular argument $\theta$ fixed. Thus each piece is obtained by
taking the scalar interval sum with kernel $b_{\ell,\theta}$ on
$G(\cdot,\theta)$, followed by integration in $\mu_k$. Call this
linearized operator $L_{\ell,I}$ before division by $k$. From the uniform maximal estimate
for atoms and duality at each $\theta$ we have
\begin{equation}\label{highp}
 \|L_{\ell,I}^*h\|_{L^p(dx\,d\mu_k)}\lesssim p\|h\|_p .
\end{equation}
A finite interval of annuli is the difference of two smooth tails,
each differing from its sharp counterpart by a bounded annular average
in the changed coordinates.

Here is the additional $L^2$ decay for large $\ell$.
The multiplier of one annulus before $\theta$ integration at frequency
$\xi$ equals $m_{\ell,\theta}(2^j\xi)$, where
\[
 m_{\ell,\theta}(\zeta)=\int b_{\ell,\theta}(\omega)
                 \widehat\gamma(\zeta\cdot\omega)\ds_n(\omega),
 \qquad \gamma(r)=\eta(r)/r
\]
with zero extension. For $R=|\zeta|>0$ there exists $c>0$ such that
\begin{equation}\label{freqdec}
 \|m_{\ell,\cdot}(\zeta)\|_{L^2(d\mu_k)}
 \lesssim 2^{C_0 k/2-c\ell}\min(R^c,R^{-c}).
\end{equation}
In fact, put $\rho=2^{-\ell}$. Cancellation gives the pointwise
bound $C\rho R$. For $R\ge1$, outside the belt
$|\theta\cdot\zeta'|\le C\rho$ rapid decay gives
$C_M(1+R|\theta\cdot\zeta'|)^{-M}$, where $\zeta'=\zeta/R$.
The $L^2(d\sigma_n)$ norm is therefore
$O((\rho+R^{-1})^{1/2})$. Integration by parts in the full spatial
annulus, where the kernel has $L^1$ derivative bounds $C_M\rho^{-M}$
of order $M$, also gives $C_M(\rho R)^{-M}$. For
$1\le R\le\rho^{-1}$ interpolate the bounds $C\rho R$ and
$CR^{-1/2}$ with exponents $1/4$ and $3/4$.
For $R\ge\rho^{-1}$ take the geometric mean of $C\rho^{1/2}$
and $C(\rho R)^{-1}$. This proves \eqref{freqdec}, for instance
with $c=1/16$, using $w_k\le2^{C_0k}$.

We detail the passage to all tails. Insert smooth Littlewood--Paley
projections on $2^j|\xi|\asymp 2^u$, $u\in\Z$, forming a partition
of unity. For each fixed $u$ denote the projected annular outputs
after $\theta$ integration by $h_j$. Plancherel, Cauchy--Schwarz
in $\theta$ and bounded frequency overlap give
\[
 \left(\sum_j\|h_j\|_2^2\right)^{1/2}
 \lesssim 2^{C_0 k/2-c\ell-c|u|}
                 \|G\|_{L^2(dx\,d\mu_k)}.
\]
For any finite sequence with these frequency supports,
$\|\sup_N|\sum_{j\ge N}h_j|\|_2\lesssim
(\sum_j\|h_j\|_2^2)^{1/2}$. Indeed, apply a smooth low pass at
$2^{u-N}$ to the full sum. Its maximal function is bounded by the
ordinary maximal function of that sum. Only $|j-N|\le C$ boundary
terms remain, bounded in $L^2$ by square summation over $N$ and
Plancherel. Take differences of tails, sum in $u$ and use duality to obtain
$\|L_{\ell,I}^*\|_{2\to2}\lesssim 2^{C_0 k/2-c\ell}$.

For $\ell\le C_1k$ sum \eqref{highp} directly. For larger $\ell$
choose $C_1$ so that the last bound is $O(2^{-c\ell/2})$ and
interpolate with \eqref{highp} at $2p$. The weight on $L^2$ is
$1/(p-1)$, so the remaining sum is bounded by
$Cp\sum_{\ell\ge1}2^{-c\ell/(2(p-1))}\lesssim p^2$.
The angular expansion identifies the sum on smooth functions and
then on $L^2$ by density. Division by $k$ gives \eqref{linmoment}.

For the smoothed signed sums, stop the angular expansion at
$L=Dk$, including the remainder $\delta_\theta-p_{L,\theta}\,d\sigma_n$.
For each difference
$p_{\ell,\theta}-p_{\ell-1,\theta}$, rotate and dilate the transverse
coordinates by $2^{-\ell}$ as in Section~\ref{full}. Before smoothing,
each transformed annulus at unit scale is supported on a fixed
annulus, has integral zero and uniformly bounded first derivatives
and size. The transformed mollifier has mass one, with longitudinal
and transverse radii at most $2^{-Dk}$ and $2^{\ell-Dk}$.
Convolution preserves the bounds on size and first derivatives.
The supports stay in fixed annuli. For local caps the longitudinal
coordinate stays bounded away from zero, and for the global first
piece the original isotropic smoothing is much smaller than the
inner radius. For the final remainder use the same coordinates at
$\ell=L$. The smoothed ray then has, at unit scale, the form
\[
 \int 2^L\psi_\theta(2^L(t-r),v)\,\frac{\eta(r)}{r}\,dr
\]
in longitudinal and transverse coordinates $(t,v)$, where
$\psi_\theta$ is a rotation of $\psi$. For longitudinal derivatives
differentiate $\eta(r)/r$ by integration by parts. Transverse
derivatives act on $\psi_\theta$ with no loss. The integral of the
remainder is zero since the ray and $p_{L,\theta}$ have equal mass.
For each piece the full dyadic sum is therefore a uniform
Calder\'on--Zygmund operator. In detail, its kernel has the usual
size and gradient bounds by annular support, while cancellation
and one integration by parts give multiplier bounds
$C\min\{2^j|\xi|,(2^j|\xi|)^{-1}\}$ in the changed coordinates.
These bounds are summable in $j$, giving a uniform $L^2$ estimate.
In the transformed coordinates the dyadic tail from $N$ differs
from the sharp truncation of the full kernel at $2^N$ only where
$|z|\asymp 2^N$, with error kernel bounded by $C2^{-nN}$ there.
Thus the error is controlled by the ordinary maximal function.
By \eqref{cot} and the smooth singular integral estimates
\cite{Stein}, the interval maximal operator for each piece has
$L^{p'}$ norm $O(p)$ uniformly in $\theta$. Returning to the
original coordinates, integrating in $\mu_k$ and using duality
give the same adjoint bound. Sum the $L+1$ pieces and divide by
$k$ to conclude.

All finite interval maxima therefore have uniform $L^2$ bounds,
by duality and measurable selection. For inputs smooth and compactly
supported in $x$ the signed series converge pointwise. Cancellation
allows subtraction of the input at $x$ at small radii and only
finitely many large annuli contribute at any given point. The same
argument identifies the full unsmoothed sum with the radial principal
value. By the maximal bounds, density and dominated convergence,
the signed sums converge almost everywhere and in $L^2$ for $L^2$
inputs. For the sharp principal value the discrepancy at a boundary
annulus is controlled by the positive single-annulus maximum on
$|G|$ and on $|\bar G|/w_k$, both in $L^2$ by \eqref{row} and the
positive estimate. This also gives the identification by density.
Arbitrary interval selections follow by restricting to increasing
finite ranges and applying Fatou's lemma to the $L^{p'}$ bound.
\end{proof}

\subsection{The modular estimate and localization}
To control the outer integral we use a function whose growth changes
at the scale $\log t=k$. For $k\ge1$ put
\begin{equation}\label{Pk}
 P_k(t)=
 \begin{cases}
 t^2,&0\le t\le1,\\
 t\big(1+\log t+k^{-1}(\log t)^2\big),&t>1.
 \end{cases}
\end{equation}
Both one-sided first derivatives at $1$ equal $2$. Above $1$ we have
$tP_k''(t)=1+2(1+\log t)/k$, so $P_k$ is increasing and convex. Directly from the
definition, $P_k(t)\lesssim t^2$ and $P_k(Ct)\lesssim_C P_k(t)$ uniformly in $k$.

For $L_k$ as in Lemma~\ref{momentlemma} and $|h|\le\ii_A$,
$|A|<\infty$, we have for every $\eps>0$
\begin{equation}\label{young}
 |\langle L_k G,h\rangle|\le C_\eps\iint P_k(|G|)\,dx\dmu(\theta)
                    +\eps|A|.
\end{equation}
Indeed, put $Z=|L_k^*h|$. On $|G|\le1$, Cauchy--Schwarz and \eqref{linmoment} give a bound
by $C_\eps\int_{|G|\le1}|G|^2+\eps|A|/2$, using the full product measure for $G$.
On $e^j<|G|\le e^{j+1}$, $j\ge0$, take $p=4(j+1)$ and $a_j=p+p^2/k$. Where $Z\le R_0
a_j$, the integrand $|G|Z$ is bounded by $CR_0 P_k(|G|)$. The integral over the rest
of that layer is at most
\[
 e^{j+1}(R_0 a_j)^{1-p}\|Z\|_p^p
 \le e^{j+1}R_0 a_j(C/R_0)^p |A|.
\]
As $a_j\le 2p^2$, the sum is at most $\eps|A|/2$ for $R_0$ large enough. This proves \eqref{young}.

\begin{proposition}\label{tailouter}
Let $\mathcal K$ be finite, $\beta_k\ge0$ and
$\sum_{k\in\mathcal K}\beta_k\le C_2$. Suppose $F(x,y)\ge1$ and
$H_k\ge0$ belongs to $L^2(dx\,dy\,d\mu_k)$ for each $k$. Assume that $b\in L^1(dx\,dy)$, where
\begin{equation}\label{xs-density}
 b(x,y)=F(x,y)-1+
 \sum_{k\in\mathcal K}\beta_k\int
 F(x,y)P_k\big(H_k(x,y,\theta)/F(x,y)\big)\dmu(\theta).
\end{equation}
For every $t>0$, on almost every $y$ slice, for every measurable
$E\subset\R^n$ and all $|G_k|\le H_k$ on the slice,
\begin{equation}\label{xs-local}
 \left|\left\{x:\sum_{k\in\mathcal K}
 \frac{\beta_k}{k}\mathcal M_k(\ii_E G_k)(x,y)>t\right\}\right|
 \lesssim_t\int_E b(x,y)\,dx .
\end{equation}
In particular, for measurable $|G_k|\le H_k$ on the product space,
\begin{equation}\label{xs-pos}
 \left|\left\{(x,y):\sum_{k\in\mathcal K}
 \frac{\beta_k}{k}\mathcal M_k G_k(x,y)>t\right\}\right|
 \lesssim_t\iint b(x,y)\,dx\,dy .
\end{equation}
The constants may depend on $C_2,D,C_D$, the dimensions and the fixed
cutoff functions, uniformly in $\mathcal K$ and the choices in
\eqref{outer-families}.
\end{proposition}

\begin{proof}
Fix any slice on which $b$ is integrable and all $H_k$ are in
$L^2(dx\,d\mu_k)$. Put $F_E=1+\ii_E(F-1)$, $J_k=\ii_E G_k$
for the signed sums and $J_k=\ii_E|G_k|$ for the positive windows.
Write
\[
 B_0=\int(F_E-1)\,dx,\qquad
 B_k=\iint F_E P_k(|J_k|/F_E)\,dx\dmu(\theta).
\]
Then $B_0+\sum_k\beta_k B_k\le\int_E b(x,y)\,dx$.
Restrict the maxima to finitely many intervals, and select a maximizing
interval and a phase for each $k$ and output point. The resulting
expression is $\sum_k\beta_k L_kJ_k$.

Take the maximal dyadic cubes $Q$ on which $\av_Q(F_E-1)>1$.
These cubes are common to all $k$. Their union $\mathcal B$ and the
union $\mathcal B^*$ of their $100\sqrt n$ dilates satisfy
$|\mathcal B|\le B_0$ and $|\mathcal B^*|\lesssim B_0$.
Moreover $\av_Q F_E\le1+2^n$, $\int_{\mathcal B} F_E\lesssim B_0$
and $F_E\le2$ almost everywhere off $\mathcal B$.
Replace $J_k$ on $Q$ by its average in $x$, obtaining $J_k^g$.
By uniform doubling and Jensen's inequality with weight $F_E$,
\[
 |Q|P_k(|\av_Q J_k|)
 \lesssim |Q|P_k\left(\frac{\int_Q |J_k|}{\int_Q F_E}\right)
 \lesssim\int_Q F_E P_k(|J_k|/F_E).
\]
Thus $\iint P_k(|J_k^g|)\,dx\dmu(\theta)\lesssim B_k$.
For $|h|\le\ii_A$ and $|A|<\infty$, \eqref{young} gives
\[
 \left|\left\langle\sum_k\beta_k L_k J_k^g,h\right\rangle\right|
 \le C_\eps\sum_k\beta_k B_k+\eps C_2|A|.
\]
Test on finite-measure subsets of the level set at $t/2$, with the
appropriate phase and $\eps(1+C_2)<t/4$. This bounds the measure
of that set by $C_t\sum_k\beta_k B_k$.

For the bad part let $\Delta_Q J=(J-\av_Q J)\ii_Q$. We first use
finitely many cubes. Outside $\mathcal B^*$ only the lags
$s=j-\log_2\ell(Q)\ge1$ contribute, by annular support.
For each fixed lag every $Q$ occurs at just one index $j$, regardless
of the interval selected at the output. The angular maps $\Pi_k$
and $J\mapsto w_kJ$ have norms at most two from $L^1(d\mu_k)$
to $L^1(d\sigma_n)$. All radial and smoothing measures have bounded
total mass. Hence for $s\le Kk$ the total $L^1$ cost before division
by $k$ is bounded by
\[
 CKk\int_{\mathcal B}\int |J_k|\dmu(\theta)\,dx
 \lesssim Kk(B_0+B_k),
\]
using $P_k(u)\ge u$ for $u\ge1$.

For $s>Kk$ write $J_k=J_k^{s,+}+J_k^{s,-}$ by splitting at
$|J_k|=2^{\alpha s}F_E$ before forming the differences $\Delta_Q$.
The part above the threshold has total $L^1$ cost, still before
normalization, at most
\[
 C\sum_{s>Kk}\iint |J_k|\ii_{\{|J_k|>2^{\alpha s}F_E\}}\,dx\dmu(\theta)
 \lesssim_\alpha\iint |J_k|\log^+(|J_k|/F_E)\,dx\dmu(\theta)
 \lesssim_\alpha B_k .
\]
For the remaining part the angular densities
$\Pi_k\Delta_Q J_k^{s,-}$ or $w_k\Delta_Q J_k^{s,-}$
have integral zero in $x$ and by \eqref{row} are bounded in modulus by
\[
 C2^{C_0k+\alpha s}(F_E+\av_Q F_E)\ii_Q .
\]
The average of this majorant on $Q$ is $O(2^{C_0k+\alpha s})$.
At fixed $s$ the restriction to the selected interval is a difference
of two tails in Lemma~\ref{tailmicro}. This applies also to a positive
window, since the differences are summed before taking absolute
values, and to the convolved annuli by the smoothed version of that
lemma. For $\widetilde\psi$ first normalize its mass and use
the unit-ball bump $3^n\widetilde\psi(3\,\cdot)/\|\widetilde\psi\|_1$
with relative scale $3\cdot 2^{-Dk}\le1$.
The resulting $L^2(dx)$ norm is at most
\[
 C2^{-cs+C_0k+\alpha s} B_0^{1/2}.
\]
Choose $0<\alpha<c/2$ and then $K$ large enough to sum in $s>Kk$
uniformly in $k$.

After division by $k$ and summation with weights $\beta_k$, the
$L^1$ cost is $O(B_0+\sum_k\beta_k B_k)$ and the $L^2$ cost is
$O(B_0^{1/2})$. Chebyshev's inequality gives the desired bad part
estimate off $\mathcal B^*$. The sum of the disjoint differences
converges in $L^2(dx\,d\mu_k)$, so the finite-cube bounds pass to
all cubes by Lemma~\ref{momentlemma} at $p=2$. Increasing the finite
families of intervals gives \eqref{xs-local}. The initial choice of
slice is independent of $E$ and $G_k$. Taking $E=\R^n$ and integrating
in $y$ proves \eqref{xs-pos}.
\end{proof}

\section{A common modular estimate for the inner operators}\label{sec:inner}

The estimate below provides one function $F$ for all angular blocks and
all the truncations in the second variable. This uniformity will allow
us to choose the two radii independently. Write $M_f=\int_{\R^{n+m}}\Phi(|f|)$.
For $\delta>0$ put
\[
 U_{k,\delta}f(x,y,\theta)=
 \int_{\sph^{m-1}}\int_\delta^\infty
 a_k(\theta,\phi)f(x,y-r\phi)\frac{dr}{r}\ds_m(\phi),
 \qquad H_k^*=\frac1k\sup_{\delta>0}|U_{k,\delta}f|.
\]
Write $U_{k,j}^{\rm ann}$ for the same integral over $0<r<\infty$
with the factor $\eta(2^{-j}r)$. With the mollifiers of Section~\ref{full} define
\[
 U_{k,M}^{\rm dy}f=\sum_{j\ge M}U_{k,j}^{\rm ann}f,\qquad
 U_{k,M}^{\rm sm}f=\sum_{j\ge M}
                 \varphi_{2^{j-Dk}}*_y U_{k,j}^{\rm ann}f.
\]
Denote their full sums in $L^2$ by $U_k f$ and $U_k^{\rm sm}f$,
respectively. The first is the principal value in $y$. All these
signed operators have zero $\mu_k$ average in
$\theta$ by the cancellation of the blocks.
For the cutoff $\chi\in C_c^\infty((1/4,4))$ with
$\chi\ge\ii_{[1/2,2]}$ put
\[
 C_{k,j}u(x,y,\theta)=\int_{\sph^{m-1}}\int_0^\infty
 |a_k(\theta,\phi)|\chi(2^{-j}r)u(x,y-r\phi)\frac{dr}{r}\ds_m(\phi).
\]
For $2^M\le\delta<2^{M+1}$ the difference of the two radial cutoffs
is bounded by one and supported in $[2^{M-1},2^{M+1}]$. Thus
\begin{equation}\label{inner-sharp}
 |U_{k,\delta}f-U_{k,M}^{\rm dy}f|\le C_{k,M}|f|.
\end{equation}
We retain the positive annulus as a separate operator on $|f|$.

\begin{proposition}\label{inner}
Let $f$ be bounded with compact support. Set
\[
 \mathcal H_k=H_k^*+\frac1k\left(
 |U_k f|+|U_k^{\rm sm} f|+\sup_M |U_{k,M}^{\rm dy}f|
 +\sup_M |U_{k,M}^{\rm sm}f|+\sup_j C_{k,j}|f|\right).
\]
There is a single measurable $F\ge1$ such that for every $k\ge1$,
\begin{equation}\label{innerest}
 \int(F-1)\lesssim M_f,\qquad
 \iiint F P_k(\mathcal H_k/F)\,dx\,dy\dmu(\theta)\lesssim M_f .
\end{equation}
Interchanging the roles of $x$ and $y$ gives the same conclusion
with the column integrals of $W_k$ in place of its row integrals,
$\psi$ in place of $\varphi$ and possibly a different $F$.
\end{proposition}

\subsection{A maximal estimate on each angular slice}
We prove the proposition in the $y$ variable. Suppress $x$ and write
\[
 B_j u(y,\theta)=
 \int_{\R^m}\int_{\sph^{m-1}}\int_0^\infty
 b(\theta,\phi)\eta_0(2^{-j}r)
 u(y-r\phi-2^{j-Dk}v)\frac{dr}{r}\ds_m(\phi)\,d\tau(v).
\]
In the two signed cases take $(b,\eta_0,u)=(a_k,\eta,f)$ and
$\tau=\delta_0$ or $d\tau(v)=\varphi(v)\,dv$. In the third case
take $(b,\eta_0,u)=(|a_k|,\chi,|f|)$ and $\tau=\delta_0$.
Let $\mathcal I$ consist of all finite integer intervals in the
signed cases and all singletons in the third. Write
\[
 \mathcal B u=\sup_{I'\in\mathcal I}\left|\sum_{j\in I'}B_j u\right|.
\]
For almost every $\theta$ we have
\begin{equation}\label{inner-ltwo}
 \|\mathcal B u(\cdot,\theta)\|_{L^2_y}\lesssim k\|u\|_{L^2_y}.
\end{equation}
In the signed cases the multiplier of $B_j$ at $\xi$, with $R=2^j|\xi|>0$,
is bounded by
\[
 C\min\{R,1,2^{C_0k}R^{-1/2}\}.
\]
Cancellation gives the first bound and \eqref{row} gives the second.
For $R\ge1$ the belt $|\xi'\cdot\phi|\le R^{-1/2}$ has measure
$O(R^{-1/2})$, and the radial Fourier transform decays rapidly off
this belt. Convolution preserves all three bounds. Insert smooth
frequency projections forming a partition on $R\asymp2^h$, $h\in\Z$.
At fixed $h$, the maximal partial sum estimate in the proof of
Lemma~\ref{momentlemma} and Plancherel bound the $L^2$ norm of the
supremum over intervals by
\[
 C\min\{2^h,1,2^{C_0k-h/2}\}\|u\|_2 .
\]
Indeed an interval is the difference of two tails and the frequency
supports have bounded overlap in $j$. Summing in $h$ gives
\eqref{inner-ltwo}. For a positive single annulus the supremum is
bounded by $C\int |a_k(\theta,\phi)|M_\phi u\ds_m(\phi)$, where
$M_\phi$ is the one-dimensional Hardy--Littlewood maximal function
along $\phi$. Fubini and the maximal theorem \cite[Chapter~I]{Stein}
give \eqref{inner-ltwo} with no loss in $k$.

For the stopping argument fix one of these cases, indexed by
$\nu=1,2,3$, and denote its input again by $f$. The sets constructed
from $|f|$ are identical in the three cases. Write $B_j^+$ for $B_j$
with $b$ replaced by $|b|$.

\subsection{The stopping sets}
For almost every $x$ form the dyadic Calder\'on--Zygmund
decomposition \cite{Stein} in $y$ at all heights $2^i$, $i=0,1,\ldots$. Let
$\cQ_i$ be the maximal cubes with $\av_Q |f|>2^i$, and let $O_i$ be their union.
Write
\[
 f=g_i+b_i,\qquad b_i=\sum_{Q\in\cQ_i}(f-f_Q)\ii_Q,\qquad f_Q=\av_Q f .
\]
We suppress $x$ when writing a slice. All integrals of functions on the product
below include $x$ unless a slice is explicitly indicated. We have
\begin{equation}\label{stops}
 \|g_i\|_\infty\lesssim 2^i,\quad
 \|g_i\|_1\le\|f\|_1,\quad
 \sum_{i\ge0}2^i|O_i|\lesssim M_f,\qquad
 \sum_{i\ge0}\int_{O_i}|f|\lesssim M_f .
\end{equation}
In fact $2^i|O_i|\le2\int_{|f|>2^{i-1}}|f|$ by absorbing the part below $2^{i-1}$,
while $\int_{O_i}|f|\le2^{i+m}|O_i|$ by maximality.

Let $E_i$ be the union of the concentric $100\sqrt m$ dilates of the cubes in
$\cQ_i$. These sets are nested, since taking a fixed concentric dilation preserves
containment of cubes. Put $E_{-1}=\R^{n+m}$,
\[
 D_l=E_l\setminus E_{l+1}\quad(l\ge-1),\qquad
 F_0=1+\sum_{l\ge0}2^l\ii_{D_l}.
\]
The $D_l$ partition the product up to a null set and $\int(F_0-1)\lesssim M_f$. On
$D_l$ use $a=l+1$, so $a\ge0$, $F_0\ge 2^{a-1}$ and $y\notin E_a(x)$. The
contribution of $\mathcal B g_a$ satisfies
\begin{equation}\label{goodin}
 \sum_{a\ge0}\int_{D_{a-1}}\int
 \frac{|\mathcal B g_a|^2}{k^2F_0}\dmu\,dx\,dy
 \lesssim M_f .
\end{equation}
The crude bound $\|g_a\|_2^2\lesssim2^a\|f\|_1$ is insufficient for summation over
$a$. Split $f=f\ii_{|f|\le2^a}+f\ii_{|f|>2^a}$ before taking the averaging
projection defining $g_a$. The first part contracts in $L^2$, and on each stopping
cube the second has average of modulus at most $C2^a$ and vanishes off $O_a$.
Consequently
\[
 \sum_{a\ge0}2^{-a}\|g_a\|_2^2
 \lesssim\sum_{a\ge0}\left(2^{-a}\int_{|f|\le2^a}|f|^2
                      +\int_{|f|>2^a}|f|\right)\lesssim M_f.
\]
Apply \eqref{inner-ltwo} to obtain \eqref{goodin}.

\subsection{A decomposition at each source point and radius}
In this subsection fix $k$. Let $\ell_i(z)$ be the side of the cube in $\cQ_i$
containing $z$ in a fixed $x$ slice, and set $\ell_i(z)=0$ if there is none. The
sequence is nonincreasing. Fix a large integer $K$ to be specified below. For
$j\in\Z$ define
\begin{align}
 I(z,j)&=\min\{i\ge0:\ell_i(z)<2^{j-Kk}\},\label{first}\\
 N(z,j)&=\#\{i\ge0:2^{j-Kk}\le \ell_i(z)\le 2^j\}.\label{N}
\end{align}
The minimum in \eqref{first} exists because $f$ is bounded.
Each positive length $\ell_i(z)$ contributes to \eqref{N} only for
$\log_2\ell_i(z)\le j\le\log_2\ell_i(z)+Kk$. Consequently
\begin{equation}\label{count}
 \sum_{j\in\Z}N(z,j)\le(Kk+1)\sum_{i\ge0}\ii_{O_i}(x,z).
\end{equation}
For a fixed $j$ and $i$, the set $\{I=i\}$ intersects $O_i$ in a union of entire
cubes of $\cQ_i$. On each such cube $N$ is constant. Indeed all earlier cubes are
ancestors or the cube itself, and $\ell_i<2^{j-Kk}$ excludes every later index
from the count. Thus
\begin{equation}\label{replace}
 \int_{\R^m}N(z,j)|g_{I(z,j)}(z)|\,dz
 \le \int_{\R^m}N(z,j)|f(z)|\,dz .
\end{equation}
More explicitly, the common value $N_Q$ of $N$ on a selected cube
$Q$ contributes $N_Q|Q||f_Q|\le N_Q\int_Q|f|$. These selected
cubes, taken over all $i$, are disjoint because $I$ is single-valued.
Where the cube at $I$ is missing, $g_I=f$. This observation justifies the
replacement even though $I$ depends on $z$.

On $D_{a-1}$ consider $B_j b_a$. For a contributing source
$z=y-r\phi-2^{j-Dk}v$ in $O_a$ one has $0<\ell_a(z)\le2^j$.
Indeed $|y-z|\le 5\cdot2^j$ and $y$ lies outside the large
dilate of the stopping cube containing $z$. We impose this source
restriction in every annulus. Put
\[
 i_*=\max\{a,I(z,j)\},\qquad d=i_*-a .
\]
If $0\le d\le k$, use the exact identity
\begin{equation}\label{split}
 b_a(z)=b_{a+d}(z)+g_{a+d}(z)-g_a(z).
\end{equation}
We call $b_{a+d}$ in \eqref{split} the far term because its supporting cubes have
side length less than $2^{j-Kk}$. The difference is zero when $d=0$. If $d>k$
retain $f(z)-g_a(z)$ without a far term. For $d\ge1$ we use the two bounds
\begin{equation}\label{window}
 2^{j-Kk}\le \ell_a(z)\le2^j,\qquad
 N(z,j)\ge d=I(z,j)-a .
\end{equation}
The first follows from the source restriction and the definition of $I$. For the
second, all indices $a,\ldots,I-1$ satisfy the two inequalities defining $N$. In
particular, for a fixed $z$ and $a$, at most $Kk+1$ values of $j$ occur in the
terms with $d\ge1$.

Write $S_{a,j}=\{z:0<\ell_a(z)\le2^j\}$ and collect the far terms in
\[
 r_{a,j}=\ii_{S_{a,j}}\bigg(
 \ii_{\{I\le a\}}b_a+\sum_{d=1}^k\ii_{\{I=a+d\}}b_{a+d}\bigg),
 \qquad I=I(\cdot,j).
\]
Apply \eqref{split} for each finite $I'\in\mathcal I$. Taking
the supremum after the triangle inequality gives
\begin{equation}\label{decomp}
 \mathcal B f\le G^{(0)}+R+\sum_{d=1}^k H_d+J+P ,
\end{equation}
where
\begin{align*}
 G^{(0)}&=\sum_{a\ge0}\ii_{D_{a-1}}\mathcal B g_a,\qquad
 R=\sum_{a\ge0}\ii_{D_{a-1}}\sup_{I'\in\mathcal I}
           \left|\sum_{j\in I'} B_j(r_{a,j})\right|,\\
 H_d&=\sum_{a\ge0}\ii_{D_{a-1}}\sum_j
       B_j^+\!\left(\ii_{S_{a,j}}\ii_{\{I=a+d\}}|g_{a+d}|\right),
       \qquad 1\le d\le k,\\
 J&=\sum_{a\ge0}\ii_{D_{a-1}}\sum_j
       B_j^+\!\left(\ii_{S_{a,j}}\ii_{\{I>a\}}|g_a|\right),\\
 P&=\sum_{a\ge0}\ii_{D_{a-1}}\sum_j
       B_j^+\!\left(\ii_{S_{a,j}}\ii_{\{I>a+k\}}|f|\right).
\end{align*}
In particular $J$ accounts for $-g_a$ also on $\{I>a+k\}$.
Only the last three expressions use positive sums over all annuli.
They can be estimated directly by Tonelli's theorem.

\subsection{The far terms}
Fix $a$ and $0\le d\le k$, and group contributions of $b_{a+d}$ by
$s=j-\log_2\ell(Q)$ for $Q\in\cQ_{a+d}$. Only $s>Kk$ is possible by \eqref{first}. For $d=0$ the
condition $I\le a$ is exactly $\ell_a<2^{j-Kk}$. For $d>0$ one needs $I=a+d$
together with $\ell_a\le 2^j$. For fixed $s$, $j$ is determined by $Q$ and all
these conditions are constant on $Q$ by nesting. Therefore the selected cubes form
a subfamily of the disjoint collection $\cQ_{a+d}$. No restriction on the output
is imposed until after estimating this sum.

For fixed $x,\theta$ apply Lemma~\ref{tailmicro} in dimension $m$
with radial cutoff $\eta_0$ to
\[
 b_Q(z,\phi)=b(\theta,\phi)(f(z)-f_Q)\ii_Q(z).
\]
In the smoothed case use the convolution in that lemma with
$\rho=2^{-Dk}$. Each interval, including a singleton, is a difference
of two tails in $2^s\ell(Q)$. The selected family is independent of
the interval, and $b_Q$ has spatial cancellation for each $\phi$
with an envelope of average at most $C2^{C_0 k}2^{a+d}$. This also
applies to the third case, where the difference on $Q$ is that of
the original $|f|$ from its own average. No angular cancellation is
used here. Integrating the squared maximal estimate in $x,\theta$
with $\mu_k$ of mass one gives the bound
\[
 C2^{-cs+C_0k}2^{a+d}|O_{a+d}|^{1/2}
\]
for the $L^2(dx\,dy\,d\mu_k)$ norm at fixed $a,d,s$. On $D_{a-1}$ the factor
$F_0^{-1/2}$ is at most $C2^{-a/2}$. By disjointness in the output variable, the
sum over $a$ at fixed $d,s$ has weighted $L^2$ norm bounded by
\[
 C2^{-cs+C_0k}
 \left(\sum_{a\ge0}2^{-a}2^{2(a+d)}|O_{a+d}|\right)^{1/2}
 \lesssim 2^{-cs+C_0k+d/2}M_f^{1/2}.
\]
For each finite interval the grouping by $s$ is justified by
absolute integrability on each annulus and disjointness of the cubes
at each height. We may thus bound $R$ by summing the corresponding
maxima in $s,d$. Fix $K$ with $cK>C_0+3$.
Summing first over $s>Kk$ and then over $0\le d\le k$ yields
\begin{equation}\label{far}
 \iiint |R|^2/F_0\,dx\,dy\dmu\lesssim M_f .
\end{equation}

\subsection{Counting the remaining terms in \texorpdfstring{$L^1$}{L1}}
Write $\|\cdot\|_{1,k}$ for the norm with measure $dx\,dy\,d\mu_k$. We claim
\begin{equation}\label{nearone}
 \sum_{d=1}^k d\,\|H_d\|_{1,k}+k\|P\|_{1,k}\lesssim k M_f .
\end{equation}
Take absolute values in the integrals, then change variables from $y$ to
$z=y-r\phi-2^{j-Dk}v$. For fixed $x,z,j,r,\phi,v$ the point
$y=z+r\phi+2^{j-Dk}v$ belongs to exactly one
$D_{a-1}$. Thus at most one $a$ survives in the sum. Where an $H_d$ term is
present, the input is $|g_{I(z,j)}(z)|$ with coefficient $d\le N(z,j)$. Where a $P$
term occurs, its coefficient $k$ is at most $N(z,j)$. Hence the whole weighted
input after this change of variables is at most
\[
 N(z,j)\big(|g_{I(z,j)}(z)|+|f(z)|\big).
\]
This bound no longer depends on $r,\theta,\phi,v$. Integrate $|b|$ by \eqref{row} and use the unit mass of $\tau$
and the fixed $dr/r$ norm of the radial cutoff. Applying \eqref{replace} at each $j$ and then
\eqref{count} and \eqref{stops} gives
\begin{align*}
 \sum_{d=1}^k d\|H_d\|_{1,k}+k\|P\|_{1,k}
 &\lesssim\sum_j\iint N(z,j)\big(|g_{I(z,j)}(z)|+|f(z)|\big)\,dz\,dx\\
 &\lesssim\sum_j\iint N(z,j)|f(z)|\,dz\,dx\\
 &\lesssim k\sum_{i\ge0}\int_{O_i}|f|\lesssim k M_f .
\end{align*}
Here the $x$ dependence in $N$, $I$, $g_i$ and $f$ is implicit. The order of
operations matters. The output indicators are used before the stopped averages are
replaced by $|f|$.

For case $\nu$ let $P_{k,\nu}^+$ be the expression defining $P$ with
$|b|$ replaced by $1$. It is independent of $\theta$. Repeating the proof of \eqref{nearone} with angular weight one gives
$k\int P_{k,\nu}^+\lesssim kM_f$. Together with \eqref{row} this yields
\begin{equation}\label{nostop}
 \int P_{k,\nu}^+\,dx\,dy\lesssim M_f,\qquad
 |P(x,y,\theta)|\le 2^{C_0k}P_{k,\nu}^+(x,y).
\end{equation}
We can now choose a common function for all blocks,
\begin{equation}\label{common}
 F=F_0+\sum_{k\ge1}2^{-k}\sum_{\nu=1}^3 P_{k,\nu}^+ .
\end{equation}
By \eqref{nostop} we have $F\ge1$ and $\int(F-1)\lesssim M_f$.
For every $k$, \eqref{common} gives $|P|/(kF)\le2^{(C_0+1)k}$.
On the interval $0\le t\le2^{(C_0+1)k}$, \eqref{Pk} yields
$P_k(t)\lesssim kt$. It follows that
\begin{equation}\label{Pbound}
 \iiint F P_k(|P|/(kF))\,dx\,dy\dmu\lesssim\|P\|_{1,k}\lesssim M_f .
\end{equation}
Here the factor $k^{-1}$ in the quadratic logarithm is essential.

\subsection{Weighted square estimates and the modular}
Suppose $e_j(z)$ are source selectors in a fixed $x$ slice,
$|e_j|\le1$ and $\sum_j|e_j(z)|\le Ck$. For every fixed $\theta$
as above we have
\begin{equation}\label{dir}
 \norm{\sum_j B_j^+(|e_j u|)(\cdot,\theta)}_{L^2_y}
 \lesssim k\|u\|_{L^2_y}.
\end{equation}
Pair the sum with $|h|$ and change variables to
$z=y-r\phi-2^{j-Dk}v$. If $\tau=\delta_0$, the radial average of
$|h(z+r\phi)|$ is bounded by $CM_\phi h(z)$. For the smoothed
operator put $q=2^{j-Dk}$. The distribution of $r\phi+qv$ under
$\eta_0(2^{-j}r)\,dr/r\,d\tau(v)$ has density bounded by
$C2^{-j}q^{1-m}$, since for each displacement the admissible $r$
range over an interval of length at most $2q$. Its support lies in
a centered box of length $C2^j$ along $\phi$ and transverse widths
$Cq$. The corresponding averages are therefore bounded by a constant
times the centered maximal function over dilates of this box.
Write $\mathcal M_{\phi,k}$ for the appropriate maximal function
in either case. Its $L^2$ norm is uniform by Fubini in the first
case and a linear change of variables in the second
\cite[Chapter~I]{Stein}. The pairing is at most
\[
 Ck\int |u(z)|\int |b(\theta,\phi)|
                   \mathcal M_{\phi,k}h(z)\ds_m(\phi)\,dz .
\]
Cauchy--Schwarz and \eqref{row} prove \eqref{dir}.

The selectors in $H_d$ and $J$ have this multiplicity by \eqref{window}, and their
inputs are restricted to $O_a$. Since $|g_{a+d}|\lesssim2^{a+d}$, disjointness of
the $D_{a-1}$ and \eqref{stops} give
\begin{align}
 \iiint\frac{|H_d|^2}{k^2 F_0}\,dx\,dy\dmu
 &\lesssim\sum_{a\ge0}2^{-a}2^{2(a+d)}|O_a|
 \lesssim 2^{2d}M_f ,\label{Htwo}\\
 \iiint\frac{|J|^2}{k^2 F_0}\,dx\,dy\dmu
 &\lesssim M_f .\label{Jtwo}
\end{align}
Thus $G^{(0)},R,J$ obey the required modular bound by \eqref{goodin}, \eqref{far},
\eqref{Jtwo}, $P_k(t)\lesssim t^2$, and $F\ge F_0$.

For the sum of the $H_d$ put $t_d=|H_d|/(kF)$. Convexity, with the unused weight placed at zero, gives
\[
 P_k\left(\sum_{d=1}^k t_d\right)
 \le\sum_{d=1}^k 2^{-d}P_k(2^d t_d).
\]
For $1\le d\le k$ we have the elementary inequality
\begin{equation}\label{absorb}
 2^{-d}P_k(2^d t)\le C d\,t+C2^{-4d}t^2\qquad(t\ge0).
\end{equation}
For $t\le 2^{10d}$ this follows from $d^2/k\le d$. Above that threshold the
logarithmic factor is bounded by $C(1+\log^2 t)\le C\sqrt t\le C2^{-5d}t$.
Inserting \eqref{absorb} and using \eqref{nearone} and \eqref{Htwo}, we obtain
\[
 \iiint F P_k\left(\frac{|\sum_{d=1}^k H_d|}{kF}\right)\,dx\,dy\dmu
 \lesssim \frac1k\sum_{d=1}^k d\|H_d\|_{1,k}
           +\sum_{d=1}^k2^{-4d}2^{2d}M_f
 \lesssim M_f .
\]
Combining the five contributions in \eqref{decomp} by convexity
and uniform doubling, using also \eqref{Pbound}, gives
\[
 \iiint F P_k\left(\frac{\mathcal B f}{kF}\right)
                   \,dx\,dy\dmu\lesssim M_f
\]
for each case, with the same $F$ from \eqref{common}.

\subsection{Passage to the full and truncated operators}
Return to the original input. In the signed cases the annular
multiplier bounds above are summable in $j$ at every nonzero
frequency, with sum at most $Ck$. Plancherel and dominated convergence
give convergence in $L^2(dx\,dy\,d\mu_k)$ for both the full sums
and every fixed lower index. A common subsequence for the countably
many limits shows that their absolute values are bounded almost
everywhere by the corresponding $\mathcal B f$.

For smooth compactly supported input, subtraction of $f(x,y)$
near zero using angular cancellation identifies $U_k f$ with the
principal value. The same identification holds almost everywhere
for bounded compactly supported input. Indeed \eqref{inner-sharp}
and \eqref{inner-ltwo} bound the sharp maximal operator on $L^2$
by $Ck$. The oscillation of the sharp truncations as $\delta\to0$
is at most twice the sharp maximal operator applied to the difference
from any smooth compactly supported approximant. It thus vanishes
almost everywhere by density. The same bound and density identify
the limit in $L^2$ with $U_k f$. For positive radii the truncations
are continuous in the radius by absolute integrability on each
truncated range, so rational radii suffice for all suprema.
By \eqref{inner-sharp}, $\mathcal H_k$ is at most a constant times
the sum of the three maximal expressions divided by $k$, the third
acting on $|f|$. Convexity and uniform doubling give \eqref{innerest}
and complete the proof of Proposition~\ref{inner}.

\section{Comparison with one spatially smoothed family}\label{xs-section}
We distinguish two operations. A smooth radial tail sums whole
annuli from a specified index onwards. Spatial smoothing convolves
each annulus with a mollifier at a scale depending on $k$.
We first work with smooth radial tails in both variables. We smooth
the $x$ annuli in space, and allow either choice in $y$. Write
$R_{k,M}=U_{k,M}^{\rm dy}$ or $U^{\rm sm}_{k,M}$. Both outputs
have zero $\mu_k$ average in $\theta$ at each spatial point.
Thus $S_{k,j}R_{k,M}f$ is the required product integral on the
$j$th $x$ annulus with angular factor $W_k$. The subtraction
in $\Pi_k$ vanishes.

\begin{proposition}\label{xs-prop}
For either choice of $R_{k,M}$ and every $\lambda>0$,
\[
 \left|\left\{\sup_{N,M\in\Z}
 \left|\sum_{k\in\mathcal K}\frac{\beta_k}{k^2}
 \sum_{j\ge N} S_{k,j} R_{k,M}f\right|>\lambda\right\}\right|
 \lesssim_D \int\Phi(|f|/\lambda).
\]
The constant is uniform in $\mathcal K$. The same statement holds
after interchanging the variables.
\end{proposition}
\begin{proof}
Take $\lambda=1$ and put $G_{k,M}=R_{k,M}f/k$. By
Proposition~\ref{inner}, $|G_{k,M}|\le\mathcal H_k$ for all $M$.
In \eqref{xs-density} take $H_k=\mathcal H_k$ and the common
$F$ from \eqref{innerest}. The $L^2$ hypothesis on $\mathcal H_k$
holds by \eqref{inner-ltwo} and \eqref{inner-sharp}. Since
$\sum_k\beta_k\lesssim1$, we obtain $\int b\lesssim_D M_f$.
Consider
\[
 Z=\sum_{k\in\mathcal K}\frac{\beta_k}{k} A_k^*\mathcal H_k,\qquad
 Y=\sup_{M\in\Z}\left|\sum_{k\in\mathcal K}
              \frac{\beta_k}{k}S_k G_{k,M}\right|.
\]
We claim that $|\{Z>t\}|+|\{Y>t\}|\lesssim_{D,t}M_f$ for
every fixed $t>0$. For $Z$ this follows directly from
\eqref{xs-pos}. For $Y$ reverse the order of integration.
Specifically, form the analogues of $w_k,\mu_k,a_k$ with $\phi$
as the outer variable and $W_k$ transposed. The inner operator
is now the full sum in $x$ with the convolution by $\psi_{h_{j,k}}$
on each annulus. Its output divided by $k$ satisfies
\eqref{innerest} in this orientation and has zero angular average
with respect to the new probability measure. Hence the outer
operator in $y$ is exactly a tail of the first or second family
in \eqref{outer-families}. Taking absolute values block by block
and applying Proposition~\ref{tailouter} proves the claim.
The change of order follows first for finite annuli. For test
functions the sums at small scales converge by cancellation,
and spatial support bounds the large scales at each point.

Fix $N,M$ at the observation point $(x,y)$ and keep them fixed
throughout the following comparison.
Let $B=B(x,2^N)$ in $\R^n$ and $E=8B$.
At $x'\in B$ all terms with $j<N$ use sources in $E$, and the
terms with $j\ge N$ on data supported in $E$ vanish for
$j>N+C_3$. Therefore
\[
 \left|\sum_{k\in\mathcal K}\frac{\beta_k}{k}
 \sum_{j\ge N} S_{k,j}G_{k,M}(x',y)\right|
 \le Y(x',y)+Z(x',y)+
 \left|\sum_{k\in\mathcal K}\frac{\beta_k}{k}
 S_k(\ii_E G_{k,M})(x',y)\right|
\]
for almost every $x'\in B$. Here the angular average of
$G_{k,M}$ with respect to $\mu_k$ is zero at every spatial
point by separate cancellation. Multiplication by $\ii_E$
preserves this identity, so the positive annuli control the
indicated errors without a projection term.

To compare the tail at $x$ and $x'$, bound the terms
$N\le j\le N+Dk+C_3$ by the two corresponding positive windows.
For $j>N+Dk+C_3$, the mean value theorem on the mollifier gives
\[
 |S_{k,j}G_{k,M}(x,y)-S_{k,j}G_{k,M}(x',y)|
 \le C2^{N+Dk-j} A_{k,j}\mathcal H_k(x,y).
\]
The geometric sum is bounded by $C A_k^*\mathcal H_k(x,y)$.
Thus the desired tail at $x$ is bounded by
\[
 C Z(x,y)+Y(x',y)+C Z(x',y)+
 \left|\sum_{k\in\mathcal K}\frac{\beta_k}{k}
 S_k(\ii_E G_{k,M})(x',y)\right|.
\]

Choose a small fixed $t>0$ such that $(2C+2)t<1$.
Let $M_x$ be the centered maximal operator in $x$ and put
$A=\{Y>t\}\cup\{Z>t\}$. Outside
\[
 \{Z>t\}\ \cup\ \{M_x\ii_A>1/4\}\ \cup\ \{M_x b>c_t\},
\]
at most $|B|/4$ of $B$ lies in $A$ on the slice. Also, by
\eqref{xs-local}, the final term exceeds $t$ on a subset of $B$
of measure at most $C_t\int_E b(\cdot,y)\le C_t 8^n c_t |B|$.
Choose $c_t$ so that this is at most $|B|/4$. Some $x'\in B$
therefore makes the tail at $x$ less than one. The exceptional
set is common to all $N,M$, and its measure is $O(M_f)$ by
\eqref{xs-pos}, the bound for $Y$, and weak type $(1,1)$ of $M_x$.
Here \eqref{xs-local} is applied only after $M$ is fixed.
All comparisons can be made simultaneously outside a null set
since the pairs of indices form a countable set. The localized
full sum is understood in $L^2$ on the slice. Its part with
$j<N$ agrees on $B$ with the unlocalized sum by the support
property, first for finite lower endpoints and then by convergence.
\end{proof}
\subsection{The remaining family of annuli}\label{reduce}
For a block $W_k$ take the product annulus with fixed radial
bumps $\eta(2^{-i}r)$ and $\eta(2^{-l}t)$ in the two variables.
Denote its convolution operator by $K_{i,l}^{(k)}$. The residual
operator is
\[
 A^{(k)}_{i,l}=(1-\psi_{2^{i-Dk}}*_x)
 (1-\varphi_{2^{l-Dk}}*_y)K_{i,l}^{(k)} .
\]
The mollifiers are as in Section~\ref{full}. We will prove
\eqref{resgoal} for these operators with $D$ fixed sufficiently large.
The calculation at the end of Section~\ref{completion} explains
why this suffices. The next two sections establish the square
estimates used in the stopping argument. The indices $i,l$
increase with spatial scale throughout.

\section{Rectangular tails of doubly cancelling pieces}\label{bm-section}

We pass from the one-parameter estimate of Lemma~\ref{bm-micro}
to annuli attached to rectangles. We first use the cancellation
in each coordinate to obtain two separate square estimates. The
order of the enlarged rectangles will then allow both cutoffs
to vary.

For integers $i,l$ define a product annular kernel
\[
 K_{i,l}(u,v)=\frac{\eta(2^{-i}|u|)\eta(2^{-l}|v|)}
 {|u|^n|v|^m}\,W(u',v'),\qquad \|W\|_\infty\le B .
\]
Dimensional normalization factors can be included in $B$.
Let $\widetilde K_{i,l}=L_i^x L_l^y K_{i,l}$, where in each
variable the options for $L$ are those in Lemma~\ref{bm-micro}
at radii $2^i,2^l$, respectively. In particular both differences
may be taken with $\rho=2^{-Dk}$. No regularity of $W$ is required.

\begin{proposition}\label{bm-prop}
Fix integers $r,t\ge1$ and put $T=\max(r,t)$. Let $\mathcal R$
be a finite indexed family of dyadic rectangles $R=I\times J$ with
$\ell(I)=2^{i(R)}$, $\ell(J)=2^{l(R)}$. For each $R$ let
\[
 \mu_R=\sum_{P,Q}b_{R,P,Q},\qquad
 P\subset I,\quad Q\subset J,\qquad
 \ell(P)=2^{-r}\ell(I),\quad \ell(Q)=2^{-t}\ell(J).
\]
Here $b_{R,P,Q}$ is integrable, supported on $P\times Q$, and
has integral zero in either spatial variable for almost every value
of the other. Write $I^*,J^*$ for fixed concentric dilations
large enough to enclose the translated annular supports, including
the smoothing. Define
\begin{align*}
 X_R&=\sum_{P,Q}\frac{\|b_{R,P,Q}\|_1}{|P\times J|}
                         \ii_{P\times J},&
 Y_R&=\sum_{P,Q}\frac{\|b_{R,P,Q}\|_1}{|I\times Q|}
                         \ii_{I\times Q},\\
 X&=\sum_R X_R,& Y&=\sum_R Y_R .
\end{align*}
For each $i,l$ put
\[
 E_i^x=\bigcup_{R:\,i(R)=i}I^*\times J^*,\qquad
 E_l^y=\bigcup_{R:\,l(R)=l}I^*\times J^* .
\]
Suppose for some $A,C_*\ge0$ and $M\ge0$ that
\begin{align}
 \|X\|_1+\|Y\|_1+\|X\|_2^2+\|Y\|_2^2
 &\le(1+T)^A M,\label{bm-pack}\\
 2^{-nr}\sum_i|E_i^x|+2^{-mt}\sum_l|E_l^y|
 &\le(1+T)^A M,\qquad
 \sum_R|R|\le 2^{C_*T}(1+T)^A M .
 \label{bm-marg}
\end{align}
Write $u_R=\widetilde K_{i(R),l(R)}*\mu_R$. There are nonnegative
functions $U_1,U_2$ such that
\begin{equation}\label{bm-result}
 \sup_{N,L\in\Z}
 \left|\sum_{\substack{R:\ i(R)\ge N\\l(R)\ge L}}u_R\right|
 \le U_1+U_2,\qquad
 \|U_1\|_1\lesssim B2^{-cT} M,\qquad
 \|U_2\|_2\lesssim B2^{-cT} M^{1/2}.
\end{equation}
The same assertion holds for $u_R=\widetilde K_{i(R)-1,l(R)-1}*\mu_R$.
The exponent $c>0$ depends only on $n,m$. The implicit constants
may depend on $A,C_*$ and the fixed smooth functions and are
uniform in the smoothing ratios.
\end{proposition}

\begin{proof}
Halving the two annular radii amounts to replacing $\eta(u)$ by
$\eta(2u)$ and halving the smoothing ratios, so we treat only the
original radii. Discard empty rectangles. We first prove two bounds that retain
their dependence on the subfamily. Let $X_R^*$ be obtained by replacing
$\ii_{P\times J}$ by $\ii_{P\times J^*}$ in $X_R$, leaving the
coefficients unchanged. Define $Y_R^*$ with $\ii_{I^*\times Q}$
similarly.
For selectors $e_R(y),f_R(x)$ with values in $\{0,1\}$ one has,
with $c_0>0$ depending only on the dimensions,
\begin{align}
 \left\|\sum_R e_R(y)u_R\right\|_2
 &\lesssim B2^{-c_0r}\left\|\sum_R e_R(y)X_R^*\right\|_2,
 \label{bm-sel-x}\\
 \left\|\sum_R f_R(x)u_R\right\|_2
 &\lesssim B2^{-c_0t}\left\|\sum_R f_R(x)Y_R^*\right\|_2.
 \label{bm-sel-y}
\end{align}
In \eqref{bm-sel-x}, fixing $y$, first integrate in the
second variable, leaving the direction $\theta$ of the first
variable free. The resulting input on $P$ has spatial cancellation
in $x$. It is bounded in absolute value, uniformly in $\theta$, by
\[
 C B\,e_R(y)\frac{\ii_{J^*}(y)}{|J|}
          \sum_Q\int_Q |b_{R,P,Q}(z,w)|\,dw
\]
at $z\in P$.
Indeed the passive annular kernel with or without the smoothing
has absolute size at most $CB/|J|$ and the stated support after
translation from $J$. Apply Lemma~\ref{bm-micro} to the indexed
cubes $P$ and use the definition of $X_R^*$. This yields \eqref{bm-sel-x}, and reversing the
variables proves \eqref{bm-sel-y}.
By duality with the maximal function in the dilated variable,
\[
 \left\|\sum_R X_R^*\right\|_2\lesssim\|X\|_2,\qquad
 \left\|\sum_R Y_R^*\right\|_2\lesssim\|Y\|_2 .
\]
For example, the integral of $|h(x,\cdot)|$ on $J^*$ is
at most $C\int_J M_y h(x,w)\,dw$. Thus if the selectors in
\eqref{bm-sel-x} run over a partition of the indices at each $y$,
the sum of the squared left sides is bounded by
$CB^2 2^{-2c_0r}\|X\|_2^2$, by positivity of the envelopes.
The analogous assertion holds in \eqref{bm-sel-y}.

We also have
\begin{equation}\label{bm-absolute}
 \left\|\sum_R |u_R|\right\|_2\lesssim B\|X\|_2 .
\end{equation}
Indeed
$|u_R|\le CB |R|^{-1}\ii_{I^*\times J^*}\sum_{P,Q}\|b_{R,P,Q}\|_1$.
Pairing with $h$ and bounding the average on
$I^*\times J^*$ by the infimum of $CM_x M_y h$ on $P\times J$
proves \eqref{bm-absolute}.

Enclose $I^*\times J^*$ in
$\widehat R=\widehat I\times\widehat J$ from one of finitely many
pairs of dyadic grids, with side lengths $2^{i(R)+a_n}$ and
$2^{l(R)+a_m}$ for fixed dimensional integers $a_n,a_m$.
This follows by using the one-third grids in each variable as
in the proof of Lemma~\ref{tailmicro}. Work with each pair of
grids separately. Put
\[
 D_0=\sum_R\ii_{\widehat R},\qquad
 H=2^{\lceil (C_*+4)T\rceil},\qquad E=\{D_0>H\}.
\]
Then $|E|\lesssim 2^{-4T}(1+T)^A M$ by \eqref{bm-marg}. By \eqref{bm-absolute}
the function $U_1=\ii_E\sum_R|u_R|$ satisfies the required $L^1$
bound. We next distinguish two ranges of the depths.

Suppose first that $t=T$ and $nr\le c_0t$. For each fixed $i$
consider the single tail
\[
 V_i=\ii_{E^c}\sup_L
 \left|\sum_{R:\,i(R)=i,\ l(R)\ge L}u_R\right|.
\]
For fixed $x$ and $i$ consider the distinct cubes $\widehat J$
belonging to rectangles in this subfamily with $x\in\widehat I$.
Label each such cube by the number of these cubes containing it,
including the cube itself, and write $p_{R,i}(x)$ for its label.
Use zero for inactive cubes. At a point $(x,y)\notin E$ the
contributing $\widehat J$ form a chain and their labels are at most
$H$. Each tail in $l(R)$ is a prefix in these labels. Write a prefix
as a disjoint union of at most one dyadic interval of each length
in $\{1,\ldots,H\}$. At each length, bound the selected sum by the
square root of the sum of the squares over all such intervals.
The selectors $\ii_{\{i(R)=i,\ p_{R,i}(x)\in A_1\}}$, with $i$
varying and $A_1$ in the dyadic partition at that length, are
disjoint at each $x$ and independent of $y$. Thus
\eqref{bm-sel-y} and the partition estimate give
\[
 \left(\sum_i\|V_i\|_2^2\right)^{1/2}
 \lesssim B(1+\log H)2^{-c_0t}\|Y\|_2 .
\]
The double supremum on $E^c$ is bounded by $\sum_i V_i$.
Each $V_i$ is supported in $E_i^x$. Consequently
\[
 \sum_i\|V_i\|_1\le
 \left(\sum_i |E_i^x|\right)^{1/2}
 \left(\sum_i\|V_i\|_2^2\right)^{1/2}
 \lesssim B(1+\log H)(1+T)^A 2^{nr/2-c_0t} M.
\]
Add this contribution to $U_1$ and take $U_2=0$.
The case $r=T$ and $mt\le c_0r$ is symmetric.
From now on $\min(r,t)\gtrsim_{n,m}T$.

Give each $\widehat R$ a fixed integer label $d_R$, the length
of the longest chain ending at $\widehat R$ in which both sides
strictly decrease by inclusion at every step. Count the last
rectangle in the length. The chain is taken in the enlarged
family, counting identical rectangles only once. For a fixed point
$(x,y)\notin E$, consider just the indices with $(x,y)\in\widehat R$.
All their labels are at most $H$. For given $N,L$ put
\[
 d_*=\max\{d_R:(x,y)\in\widehat R,\ i(R)\ge N,\ l(R)\ge L\},
 \qquad \max\varnothing=0 .
\]
For every index at this point there is an exact identity
\begin{equation}\label{bm-prefix}
 \ii_{\{i(R)\ge N,\ l(R)\ge L\}}
 =\ii_{\{d_R\le d_*\}}\big(
     \ii_{\{i(R)\ge N\}}+\ii_{\{l(R)\ge L\}}-1\big).
\end{equation}
In fact a rectangle with both $i(R)<N$ and $l(R)<L$ would be
strictly contained in both sides of a rectangle attaining $d_*$
when $d_*>0$. This uses the common point and dyadic nesting in
each coordinate. Appending it to a longest chain would give
$d_R>d_*$. Thus among indices with $d_R\le d_*$ at least one of
the two inequalities holds. The case $d_*=0$ is immediate.

We explain the estimate for the first term on the right of
\eqref{bm-prefix}. At each $y$ consider the distinct cubes
$\widehat I$ for which some $\widehat I\times\widehat J$
has $y\in\widehat J$. Let $p_R(y)$ be the number of such cubes
containing $\widehat I$ of the given rectangle, including
$\widehat I$ itself, when $y\in\widehat J$. Set $p_R(y)=0$ otherwise.
At $(x,y)\notin E$ the contributing cubes form a chain, so
$i(R)\ge N$ selects a prefix in $p_R(y)$, of length at most $H$.
The important point is that $p_R(y)$ is independent of $x$.
Thus the first term is bounded by the supremum of sums over
two prefixes of $\{1,\ldots,H\}$, in $d_R$ and $p_R(y)$.
Each prefix is a disjoint union of at most one dyadic interval
of each length. For fixed lengths of the two intervals, bound
the selected sum by
\[
 \left(\sum_{A_1,A_2}
 \left|\sum_R \ii_{\{d_R\in A_1\}}
              \ii_{\{p_R(y)\in A_2\}}u_R\right|^2\right)^{1/2},
\]
where the outer sum is over the dyadic partitions at those
lengths. The partition estimate following \eqref{bm-sel-x}
bounds its $L^2$ norm by $CB2^{-c_0r}\|X\|_2$.
The second term of \eqref{bm-prefix} is treated with the roles
interchanged using \eqref{bm-sel-y}. The last term requires only
the prefix in $d_R$. Consequently the desired supremum restricted
to $E^c$ has $L^2$ norm at most
\[
 C B (1+\log H)^2\big(2^{-c_0r}\|X\|_2+
                        2^{-c_0t}\|Y\|_2\big).
\]
Since both $r$ and $t$ are comparable to $T$, this is the bound
for $U_2$ in \eqref{bm-result}. Summing over the finitely many
grid pairs finishes the proof.
\end{proof}

\begin{remark}
The result also holds for countable families satisfying both
\eqref{bm-pack} and \eqref{bm-marg}. In fact \eqref{bm-absolute} gives absolute
convergence almost everywhere. The exceptional sets and the
two nonnegative majorants in the proof can be defined using the
full family and the bounds follow by finite exhaustion.
\end{remark}

\begin{remark}\label{bm-flex}
The same conclusion holds if the first bound in \eqref{bm-marg}
has $2^{-C_1r}$ and $2^{-C_2t}$ in place of $2^{-nr}$ and
$2^{-mt}$, for fixed $C_1\ge n$ and $C_2\ge m$.
Indeed, the two cases estimated by Cauchy--Schwarz then use
$C_1r\le c_0t$ and $C_2t\le c_0r$, respectively. In the remaining
case both depths are still bounded below by a dimensional multiple
of $T$. In this version the decay exponent may also depend on
$C_1,C_2$.
\end{remark}

\section{A stopping decomposition for the residual}
\label{uni-sec}

Use dyadic cubes $I_p\subset\R^n$, $J_q\subset\R^m$ of sides
$2^p$ and $2^q$. Write $E_p^x,E_q^y$ for conditional averages
and put $D_p^x=E_{p-1}^x-E_p^x$, $D_q^y=E_{q-1}^y-E_q^y$. Initially use a bounded nonnegative
compactly supported $f$. General inputs can be split into the four
nonnegative parts of their real and imaginary components. Call a rectangle
high if it or one of its dyadic ancestors in the product order has
average of $f$ greater than two. Write $O$ for the union of all high
rectangles and $M_f=\int\Phi(f)$. Then $|O|\lesssim M_f$ by
applying the two ordinary dyadic maximal operators successively and
using the composition argument of Section~\ref{full}.

For each $J_q$ take the maximal cubes $I$ with $I\times J_q$ high.
In the $y$ slice these form a disjoint family $\mathcal I_q(y)$
which is constant on $J_q$. Put
\[
 u_q=D_q^yf,\qquad H_q=1+E_q^yf,\]
\[
 b_{I,q}(x,y)=\ii_I(x)(u_q(x,y)-\av_I^xu_q(\cdot,y)),
 \qquad g_q=u_q-\sum_{I\in\mathcal I_q(y)} b_{I,q}.
\]
Each $b_{I,q}$ is understood to vanish on slices where $I$ is
not selected. Both $b_{I,q}$ and $g_q$ are $y$ martingale differences
at scale $q$. The product of the $x$ parent of a selected cube
with $J_q$ is not high. In particular
$\av_I^x H_q\le 1+2^{n+1}$.

\begin{lemma}\label{uni-entropy}
With $a_{I,q}(y)=\av_I^x|b_{I,q}(\cdot,y)|$, one has
\[
 \left\|\sum_q g_q\right\|_2^2+
 \sum_q\int_{\R^m}\sum_{I\in\mathcal I_q(y)}
     |I|a_{I,q}(y)^2\,dy\lesssim M_f .
\]
\end{lemma}
\begin{proof}
For $L(t)=(1+t)\log(1+t)-t$ and $0\le s\le 2^m t$, the
identity $L''(v)=1/(1+v)$ gives
\[
 L(s)-L(t)-L'(t)(s-t)\ge c_m\frac{|s-t|^2}{1+t}.
\]
Take $s=E_{q-1}^yf$ and $t=E_q^yf$. The linear term integrates
to zero on each $J_q$. Telescoping over $q$ and using Jensen's
inequality gives $\sum_q\int|u_q|^2/H_q\lesssim\int L(f)
\lesssim M_f$. On selected cubes,
\[
 (\av_I^x|u_q|)^2\le(\av_I^x H_q)\av_I^x(|u_q|^2/H_q)
 \lesssim \av_I^x(|u_q|^2/H_q).
\]
This estimates both the good average and half of $a_{I,q}$.
Off the cubes $H_q\le 3$ almost everywhere. Orthogonality of
$g_q$ in $y$ completes the proof.
\end{proof}

Let $W_k$ be an angular block with $\|W_k\|_\infty\le 2^{C_0k}$.
Write $A_{i,l}$ for the annular integral with the cutoffs
$\eta(2^{-i}r),\eta(2^{-l}t)$ and angular function $W_k(\theta,\phi)$,
integrated against $d\sigma_n(\theta)d\sigma_m(\phi)\,dr/r\,dt/t$,
followed in $x$ and $y$ by $I-\psi^x_{2^{i-Dk}}*_x$ and
$I-\psi^y_{2^{l-Dk}}*_y$, respectively. The bumps are smooth
probabilities supported in the unit ball, rescaled to the indicated
lengths. For a cube $I$ write $h(I)=\log_2\ell(I)$.

\begin{proposition}\label{uni-fixed}
For $D$ sufficiently large, each fixed integer $N$ satisfies
\[
 \left\|\sup_{M\in\Z}\left|
 \sum_{i\ge N,\ l\ge M}\ \sum_q
 \sum_{I:\,h(I)\le i}
 A_{i,l} b_{I,q}\right|\right\|_2
 \lesssim 2^{-cDk} M_f^{1/2}.
\]
The estimate is uniform in $N$ and holds with no lower bound in $i$.
\end{proposition}

\begin{proof}
First use finite ranges. Fix $s=i-h(I)\ge0$ and a direction
$\phi\in\sph^{m-1}$. Denote the $x$ annular integral with angular
function $W_k(\cdot,\phi)$ and its $x$ high pass by $C_i^\phi$.
Set
\[
 F_q(x,y,\phi)=
 \sum_{I:\,h(I)+s\ge N} C_{h(I)+s}^\phi b_{I,q}(x,y).
\]
The terms vanish where their cubes are not selected. The restriction
in this formula is independent of $y$, so $F_q$ is still a $y$
martingale difference at scale $q$. We have
\begin{equation}\label{uni-xmicro}
 \sum_q\|F_q\|_{L^2(dx\,dy\,d\sigma_m)}^2
 \lesssim 2^{2C_0 k-2c_1s}M_f .
\end{equation}
Indeed, for $s\ge1$ apply Lemma~\ref{bm-micro} on each slice with
$L_C$ equal to the spatial difference and $A_C=2^{C_0k}|b_{I,q}|$.
The subfamily selected by $h(I)+s\ge N$ only decreases the bound
for the nonnegative averages on the right of \eqref{bm-micro-eq}.
For $s=0$ use the positive radial estimate \eqref{bm-radial} at
the cube scale. Squaring, integrating and summing in $q$ gives
\eqref{uni-xmicro} by Lemma~\ref{uni-entropy}.

Take smooth Littlewood--Paley multipliers $P_a^y$ adapted to
$|\zeta|\asymp 2^{-a}$ and summing to one off the origin.
For any Hilbert-valued martingale difference $v_q$ at scale $q$,
\begin{equation}\label{uni-lp}
 \|P_{q+v}^y v_q\|_2\lesssim 2^{-|v|/2}\|v_q\|_2.
\end{equation}
For $v\ge0$ use $E_q^y v_q=0$, duality and the cube Poincar\'e
inequality at length $2^q$. For $v<0$, $v_q$ is constant on
the children of side $2^{q-1}$. Translating by $w$ changes it in
$L^2$ by at most
$C\min(1,(2^{-q}|w|)^{1/2})\|v_q\|_2$, by counting the boundary
strips in each child. Integrate this inequality against the modulus
of the mean-zero kernel of $P_{q+v}^y$.

The remaining $y$ operator $B_l$ acts on functions of $(y,\phi)$
by the directional radial integral, integration in $\phi$ and the
$y$ high pass. At frequency $\zeta$ its functional on
$L^2(d\sigma_m)$ has norm at most
\[
 C\min(1,2^{-Dk}R)\min(1,R^{-1/2}),\qquad R=2^l|\zeta|.
\]
Indeed $\gamma(t)=\eta(t)/t$ extended by zero is smooth and its
Fourier transform is rapidly decreasing. Integrating
$|\widehat\gamma(2^l\zeta\cdot\phi)|^2$ over the sphere gives
$O(\min(1,R^{-1}))$ by the measure of equatorial belts.
The other factor is the high-pass multiplier bound. On fixing
$t=l-q$ and $v$, this proves
\[
 \| B_{q+t}P_{q+v}^y F_q\|_2
 \lesssim 2^{-c_2(Dk+|t-v|)}2^{-|v|/2}\|F_q\|_2
\]
for some $c_2>0$, using \eqref{uni-lp}.
The outputs on the left have boundedly overlapping $y$ frequency
supports as $q$ varies. The maximal partial sum inequality used
in Lemma~\ref{momentlemma}, now in $y$, bounds the $L^2$ norm of
the supremum of their tails $q\ge M-t$ by the square root of the
sum of the squared norms. Sum in $v,t,s$ and apply
\eqref{uni-xmicro}. This gives
$C2^{C_0k-c_2Dk}M_f^{1/2}$, proving the claim after increasing
$D$. The square-summable majorants in $q$ and geometric bounds in
$s,t,v$ justify removal of the finite ranges by approximation.
\end{proof}

\begin{remark}\label{fixed-subfamily}
At each fixed $s,t$, the same proof works after restricting to any
subfamily of the source rectangles $I\times J_q$, since each such
restriction preserves the $y$ martingale difference property.
The resulting bound is
\[
 C2^{C_0k-c_3(s+Dk+|t|)}
 \left(\sum_{I\times J_q\ \mathrm{selected}}
 |I|\int_{J_q}a_{I,q}(y)^2\,dy\right)^{1/2}
\]
with $c_3>0$ small. Indeed sum the displayed convolution of the
two geometric sequences in $v$. The argument uses only support on
$I\times J_q$, cancellation in $x$, and the martingale difference
property in $y$. It therefore applies to replacements with these
properties if $a_{I,q}$ is computed from the replacement.
\end{remark}

\section{Separation of the two stopping conditions}
\label{ag-sec}

For a source point $(z,w)$ define
\[
 h(q)=\max\{p:I_p(z)\times J_q(w)\ \text{is high}\},\qquad
 g(p)=\max\{q:I_p(z)\times J_q(w)\ \text{is high}\}.
\]
Here $I_p(z),J_q(w)$ are the dyadic cubes of the indicated
generations containing the respective coordinates, and a missing
maximum is $-\infty$. In this section $g(p)$ is a generation, distinct
from the good function $g_q$. Here and below a low rectangle means one that is not high. The high pairs form a lower set,
so that $p\le h(q)$ if and only if $q\le g(p)$.
In particular
\[
 \sum_{I\in\mathcal I_q(w)} b_{I,q}(z,w)
 =\sum_{p\le h(q)} D_p^xD_q^y f(z,w).
\]
This identity follows from telescoping in $x$ on every selected cube.

For fixed annuli $i,l$, write $I=I_{i+1}$, $J=J_{l+1}$ and
$R=I\times J$. Discard all outputs in
\[
 \Lambda=\{M_xM_y\ii_O>c_*\},
\]
where the ordinary maximal operators act in the two spatial
variables. The $L^2$ maximal theorem gives $|\Lambda|\lesssim M_f$.
Take $c_*>0$ so small that whenever a source in $R$ contributes
to an output off $\Lambda$, then
\begin{equation}\label{ag-low}
 |R\cap O|< |R|/8 .
\end{equation}
Indeed the possible output lies in a fixed dilation of $R$, by
the compact support of both annuli and the smoothing kernels.
A fixed enlargement of $R$ containing the output is available in
the two maximal operators. In particular $R$ is not high.
After the algebraic splitting below the two unilateral expressions
can be estimated without imposing \eqref{ag-low}, since the discarded
rectangles give no contribution at the outputs under consideration.

Put $a=h(l+1)$, $b=g(i+1)$ on each such $R$. Thus $a\le i$
depends only on $z$ in $I$ and $b\le l$ depends only on $w$ in $J$.
The high pairs $(p,q)$ split into three disjoint ranges
\begin{align*}
 &q>b,\quad p\le h(q)\le i,\\
 &q\le b,\quad p>a,\quad q\le g(p)\le l,\\
 &q\le b,\quad p\le a .
\end{align*}
Conversely each pair in any of the displayed ranges is high.
In the last range this follows from $p\le a$ and $q\le l+1$.
The first range gives precisely the unilateral expression of
Proposition~\ref{uni-fixed}, since $q>b$ is equivalent to $h(q)\le i$.

For the second range use the symmetric stopping decomposition,
with $v_p=D_p^xf$. On each maximal $y$ stopping cube $S$
of generation $g=g(p)\le l$, replace the usual bad function
$(v_p-\av_S^y v_p)\ii_S$ by
\begin{equation}\label{ag-refine}
 \ii_S\sum_{q\le\min(g,g(i+1))} D_q^yv_p .
\end{equation}
This expression imposes exactly the additional condition $q\le b$.
If $p\ge i+1$, the extra condition holds automatically, since
$g(p)\le g(i+1)$. For $p<i+1$, the additional stopping cubes
in $y$ are determined by $I_{i+1}$ and are therefore constant
on each $I_p$. Inside $S$ they form a disjoint subfamily
$\mathcal Q_S$ of subcubes of $S$, allowing $S$ itself.
By telescoping, \eqref{ag-refine} equals
\[
  \sum_{Q\in\mathcal Q_S}\ii_Q(v_p-\av_Q^yv_p).
\]
It vanishes away from the selected subcubes, has mean zero in
$y$ on $S$, and is an $x$ martingale difference at generation
$p$. The latter assertion follows because the selection is constant
on $I_p$ and the operations on $v_p$ are linear in $y$.
Its $L^1(S)$ norm in $y$ is at most twice that of
$(v_p-\av_S^yv_p)\ii_S$, by subtracting this constant average
before forming each difference. Thus the symmetric form of the
entropy estimate applies uniformly. In using the proof of
Proposition~\ref{uni-fixed} in this orientation one fixes $i-p$
before summing in $p$, so the dependence on $i$ in
\eqref{ag-refine} causes no extra summation.

Finally let $\mathcal P(R)$ consist of the maximal $P\subset I$
with $P\times J$ high, and let $\mathcal Q(R)$ consist of
the maximal $Q\subset J$ with $I\times Q$ high.
The third range, summed before applying $A_{i,l}$, gives
\begin{equation}\label{ag-cross}
 \sum_{P\in\mathcal P(R),\,Q\in\mathcal Q(R)} c_{P,Q},\qquad
 c_{P,Q}=\ii_{P\times Q}(I_x-\av_P^x)(I_y-\av_Q^y)f .
\end{equation}
Here $I_x,I_y$ denote identity operators. In fact the two stopping
partitions on $R$ act independently, and telescoping first in
one variable and then in the other gives \eqref{ag-cross}.
Every term has integral zero in either spatial variable with the
other fixed, and $\|c_{P,Q}\|_1\le4\int_{P\times Q} f$.
These identities can be read first for a finite dyadic martingale
expansion. Equivalently one can take the telescoping limits on the
individual stopping cubes by dyadic differentiation, and use
orthogonality for the sum of the high Haar coefficients.

\subsection{The short ranges in both variables}
Define $r=\log_2(\ell(I)/\ell(P))$ and
$t=\log_2(\ell(J)/\ell(Q))$ in \eqref{ag-cross}.
Both are positive integers. For any positive integer $L$,
\begin{equation}\label{ag-short}
 \sum_{\substack{i,l,R:\ \eqref{ag-low}\\
                 P\in\mathcal P(R),\,Q\in\mathcal Q(R)\\
                 1\le r,t\le L}}
       \int_{P\times Q} f
 \lesssim L^2 M_f .
\end{equation}
Here and below the sum in $R$ runs over the dyadic rectangles
of side lengths $2^{i+1},2^{l+1}$.

To prove \eqref{ag-short}, fix the two residue classes of $i,l$
modulo $L$. Fix $i$ in its class and a source coordinate $z$.
For each $w$ that contributes, the generation $g(i+1)$ of its
cube $Q$ is determined by $I_{i+1}(z)$ and $w$. The condition
$1\le l+1-g(i+1)\le L$ determines at most one $l$ in its
class. Then $J$ and the maximal cube $P$ containing $z$ are
also determined. Consequently the integral charged at fixed
$i,z$ is at most the integral of $f(z,\cdot)$ over the union
of all the qualifying cubes $J$. Take the maximal members $J$
of this union, working initially with finite ranges. They are
disjoint and each retains all the properties of a qualifying cube.

For each retained $J$ put
\[
 G_{I,J}=\{w'\in J:|I\cap O_{w'}|< |I|/2\},\qquad
 O_{w'}=\{z':(z',w')\in O\}.
\]
By \eqref{ag-low}, $|G_{I,J}|\ge 3|J|/4$. For all $w'\in G_{I,J}$
we have $z\in P\subset O_{w'}$, and
\[
 \int_J f(z,w)\,dw
 \lesssim\int_{G_{I,J}}\max(1,M_y f(z,w'))\,dw' .
\]
The charged sets in $(z,w')$ are disjoint even as $i$ varies
in its class. Indeed, if $i'<i$, then $i'\le i-L$, so that
$I_{i'+1}(z)\subset P\subset O_{w'}$, contradicting the defining
density condition at $i'$. For a single residue pair the total
is therefore bounded by
\[
 C\int_O\max(1,M_y f)
 \lesssim |O|+\int_{\{M_y f>1\}} M_y f
 \lesssim M_f.
\]
For the final inequality split $f$ at $u/2$ in the weak $(1,1)$
inequality for $M_y$ at height $u\ge1$ and integrate
$C u^{-1}\int_{\{f>u/2\}} f$ over $1\le u<\infty$, including
the level-one term. Summing the residue pairs and taking increasing
finite ranges proves \eqref{ag-short}.

Since $\|W_k\|_1\lesssim1$ and both high passes have uniformly
bounded $L^1$ norms, each $A_{i,l}$ has $L^1$ operator norm
bounded independently of $k,i,l$. Thus the double maximal
contribution of \eqref{ag-cross} with $r,t\le L$ off $\Lambda$
has $L^1$ norm at most $C L^2M_f$, simply by summing absolute
values. With $L=Kk$ this can be summed against $\beta_k/k^2$.

\subsection{Packing for the longer ranges}
\label{fp-sec}
Fix $r,t\ge1$, write $T=\max(r,t)$ and retain only
$R=I_{i+1}\times J_{l+1}$ satisfying \eqref{ag-low} for which
both families in \eqref{ag-cross} have members of the prescribed
generations. In this subsection all sums over $P,Q$ are restricted
to these generations. Apply the notation of Proposition~\ref{bm-prop}
with $i(R)=i+1$, $l(R)=l+1$ and $b_{R,P,Q}=c_{P,Q}$, initially
on finite subfamilies. We verify \eqref{bm-pack} and \eqref{bm-marg}
with $M=C M_f$, $A$ an absolute constant and $C_*=n+m$.

For the first function write
\[
 X=\sum_{I,J,P} w_{P,J}\ii_{P\times J},\qquad
 w_{P,J}=\frac{\sum_Q\|c_{P,Q}\|_1}{|P|\,|J|}.
\]
The cube $I$ is determined by $P$ and $r$. For fixed $I,P$
and any qualifying $J_0$, one has
\begin{equation}\label{fp-carl}
 \sum_{J\subseteq J_0} w_{P,J}|J|\lesssim |J_0|.
\end{equation}
In fact the $Q$'s throughout this sum are distinct maximal cubes
with $I\times Q$ high. Each determines its ancestor $J$ by $t$,
so all the $Q$'s are disjoint. The left side is therefore at most
$4|P|^{-1}\int_{P\times J_0} f$. Since the product of the parent of
$P$ with $J_0$ is not high, this proves \eqref{fp-carl}.

Let $H\ge0$ be a bounded test function. For fixed $i,z$ there is at
most one candidate $P$ containing $z$, of side $2^{i+1-r}$. For
each $u>0$ take the maximal qualifying $J_0$ with
$\av_{J_0} H(z,\cdot)>u$. By \eqref{fp-carl}, the sum of
$w_{P,J}|J|$ over the cubes with average greater than $u$ is
bounded by a constant times the sum of $|J_0|$ over these maximal cubes. Replace each $J_0$ by
$G_{I,J_0}$ as in the proof of \eqref{ag-short}, at a constant
cost. On the replacement set we have $(z,w')\in O$ and
$M_y H(z,w')\gtrsim u$. The sets at a fixed $z$ are disjoint
as $i$ runs in one residue class modulo $r$. Indeed, at a
smaller index $i'\le i-r$ the new $x$ cube is contained in
$P\subset O_{w'}$, contrary to the density requirement.
Integrating in $z,u$ and summing the $r$ classes gives
\begin{equation}\label{fp-dual}
 \int X H\lesssim r\int_O M_y H.
\end{equation}
Taking $H=1$ and then using $L^2$ duality gives
$\|X\|_1\lesssim r|O|$ and $\|X\|_2\lesssim r|O|^{1/2}$.
The identical argument in the other variable gives
$\|Y\|_1\lesssim t|O|$ and $\|Y\|_2\lesssim t|O|^{1/2}$.

To verify the support estimates put
\[
 F_i=\bigcup_{R:\,i(R)=i+1}\ \bigcup_{P\in\mathcal P(R)}P\times J,
 \qquad V_i=\bigcup_{R:\,i(R)=i+1}R .
\]
At fixed $i,z$ take the maximal qualifying $J$ as in the preceding
argument, now without a condition on $H$. The replacement by
$G_{I,J}$ and the same disjointness modulo $r$ yield
$\sum_i|F_i|\lesssim r|O|$. For each fixed $w$ the $I$'s of
one generation are disjoint and each $I$ contributing to the
slice of $V_i$ contains a $P$ of relative measure $2^{-nr}$
contributing to the slice of $F_i$. Consequently
$|V_i|\le 2^{nr}|F_i|$. Moreover $E_{i+1}^x$ is contained in a
fixed positive level set of $M_x M_y\ii_{V_i}$. The $L^2$
maximal theorem gives
\[
 \sum_i|E_{i+1}^x|\lesssim\sum_i|V_i|
 \lesssim 2^{nr}r|O|.
\]
Interchanging the variables gives $\sum_l|E_{l+1}^y|
\lesssim 2^{mt}t|O|$. Finally for fixed $i,z$, the candidate
$P$ is unique and the $Q$'s are disjoint as $J$ varies, as in
\eqref{fp-carl}. Every retained rectangle contains at least one
pair $P,Q$. Hence
\[
 \sum_R |R|
 \le 2^{nr+mt}\sum_{R,P,Q}|P\times Q|
 \le 2^{nr+mt}\sum_i |F_i|
 \lesssim 2^{(n+m)T}r |O|.
\]
This completes both packing estimates.

For $W=W_k$ the quantity $B$ in Proposition~\ref{bm-prop} is
at most $2^{C_0 k}$ up to dimensional constants. The annular
radii $2^i,2^l$ here are half the side lengths of $I,J$,
respectively. This replaces the fixed annular bump $\eta(u)$
in that proposition by $\eta(2u)$ and the smoothing ratio by
$2^{-Dk-1}$. Both modifications are allowed in its proof.
There are at most $2T$ pairs of positive integers $r,t$ with
maximum $T$. Thus summing \eqref{bm-result} over $T>Kk$ costs
\[
 C\sum_{T>Kk}T\,2^{C_0k-cT}\lesssim 2^{-c'k}
\]
for sufficiently large fixed $K$. The two resulting majorants
have norms at most $C2^{-c'k}M_f$ in $L^1$ and
$C2^{-c'k}M_f^{1/2}$ in $L^2$, respectively. They can be summed
over $k$ with weights $\beta_k/k^2$. Together with
\eqref{ag-short} and $|\Lambda|\lesssim M_f$, this proves the
level-one bound for the full contribution of \eqref{ag-cross}.

\section{Maximal estimates for the unilateral sums}\label{runs}
We now allow both cutoffs to vary in Proposition~\ref{uni-fixed}.
The proof has three steps. We first collect rectangles with the same
maximal first cube. We then apply the rank identity \eqref{bm-prefix}
to the two cutoff conditions. Finally we distinguish whether the
second annulus stays within the scale of the largest second cube
or passes beyond it. The common majorant in Section~\ref{rb-sec}
is used in the first case.
After interchanging the variable names we also allow the refinement
\eqref{ag-refine}. In the present notation, if $q<l+1$, this
retains differences on the maximal subcubes $P$ of $I$ for which
$P\times J_{l+1}$ is high. Fix
\[
 h=\log_2\ell(I),\qquad s=i-h\ge0,\qquad t=l-q\in\Z .
\]
Polynomial factors below mean $C(1+s+|t|+Dk)^A$ with fixed
exponents. We estimate finite sums first.

\subsection{Maximal rectangles for a fixed stopping cube}
For every selected $I\times J_q$ let $J_0$ be the largest dyadic
ancestor of $J_q$ with $I\times J_0$ high. Write $j_0=\log_2\ell(J_0)$
and call $I\times J_0$ the top. These are maximal high rectangles
in the product order, since the parent of $I$ paired with $J_q$
is already low. For fixed $I$, distinct tops have disjoint second
sides. For fixed $J_0$ their first sides are disjoint.
An output from a top lies in the concentric enlargement with side
lengths $C2^s\ell(I)$ and $C2^{t^+}\ell(J_0)$, $t^+=\max(t,0)$.
Keep a top only if this enlargement meets $\Lambda^c$.
\begin{lemma}\label{run-pack}
For any subcollection $\mathcal U$ of retained tops and
$V=\bigcup_{R\in\mathcal U}R$, $1\le b<\infty$,
\[
 \sum_{R\in\mathcal U}|R|\lesssim (1+s+t^+)^2 |V|,
 \qquad
 \left\|\sum_{R\in\mathcal U}\ii_R\right\|_b
 \lesssim_b (1+s+t^+)^2 |V|^{1/b}.
\]
\end{lemma}
\begin{proof}
For $R=I\times J_0$ take the original grid ancestors at
$s+C_1,t^++C_1$ generations above its sides. The density of
$V\subset O$ on their product is at most $1/2$, since a fixed
dilation contains a point off $\Lambda$. Take $c_*$ sufficiently
small. On $R$ the starting average is one. Telescope first in $x$
and then in $y$. Each increment on $R$ is bounded by
$C M_y|D_p^x\ii_V|$ or $C M_x|D_b^y\ii_V|$, respectively, with
$p$ in the indicated window above $h$ or $b$ above $j_0$.
By Cauchy--Schwarz the integral of the sum of their squares on $R$
is at least $c|R|/(1+s+t^+)$. For a fixed $p$ there are at most
$s+C_1$ possible $h$ and the tops of each $h$ are disjoint.
The same holds for $b$ and $j_0$. Sum and apply the $L^2$ maximal
theorem and orthogonality. For the second bound pair with $u\ge0$.
The subcollection where $\av_R u>v$ has union in
$V\cap\{M_xM_y u>cv\}$. Integrate the first estimate in $v$,
then use H\"older and the maximal theorem.
\end{proof}
\subsection{The reduction to partitions}
Write $B_{I,J_q}$ for the input $b_{I,q}$ on $I\times J_q$ or its
refinement. It has both cancellations. Put
\[
 e_{I,J_q}=|I|\int_{J_q}(\av_I^x |B_{I,J_q}|)^2\,dy .
\]
Their sum is at most $C M_f$ by Lemma~\ref{uni-entropy} and
\eqref{ag-refine}. At fixed $s,t$ enclose the outputs in rectangles
$\widehat I\times\widehat J$ as in Proposition~\ref{bm-prop},
of generations $i+C_n,\max(q,l)+C_m$. Work in each pair of grids
separately. Use the same $\widehat I$ for fixed $I,s$.
Every enlarged rectangle of a given top lies in
$\widehat I\times J_0^*$ with $J_0^*$ the concentric dilation
by $C2^{t^+}$. The number of distinct first sides contributing
at a point, and hence the longest strict chain through it, are
bounded by
\[
 Z=\sum_{I\times J_0}\ii_{\widehat I\times J_0^*},
 \qquad \int Z\lesssim (1+s+t^+)^2 2^{ns+mt^+}M_f.
\]
Discard $\{Z>H\}$ with $H=2^{C_4(1+s+|t|+Dk)}$ a dyadic integer
and $C_4$ large. These exceptions have summable measures in
$s,t,k$ with sum $O(M_f)$.

Use the strict chain label $d_R$ for the enlarged rectangles and
the first-coordinate rank $p_R(y)$ in Proposition~\ref{bm-prop}.
The shift between the second generation and $l$ is constant
at fixed $t$. By \eqref{bm-prefix} and binary decomposition the
maximal sum is bounded off these exceptions by
$O((1+\log H)^2)$ square functions of the following two kinds.
\begin{enumerate}
\item For a partition by fixed $d_R$ intervals take the square
sum of the separate maximal $l$ tails or full sums. Their
$L^2$ norm is at most
\begin{equation}\label{rn-first}
 C2^{C_0 k-c(s+Dk+|t|)} M_f^{1/2}
\end{equation}
by Remark~\ref{fixed-subfamily} and addition
of the energies $e_{I,J_q}$. The refinement preserves the
martingale difference and spatial integral needed there.
\item For the $i$ tails first partition by fixed $d_R$ intervals
indexed by $a$. Within each such group partition by intervals of
$p_R(y)$ indexed by $b$. The required bound is for
\begin{equation}\label{rn-array}
 \left(\sum_{a,b}\left|
 \sum_{R=I\times J_q:\,d_R\in a}
    \epsilon_{I,b}(y) A_{i,l}B_{I,J_q}\right|^2\right)^{1/2}.
\end{equation}
Here $\epsilon_{I,b}$ are disjoint indicators in $b$, independent
of $x$. For fixed $\widehat I,y$ the rank is the same for every
contributing $\widehat J$. Extend it to all $y$ by counting
active ancestors of $\widehat I$ without requiring membership
in a particular $\widehat J$.
\end{enumerate}
The first partition is fixed on the indices and can be inserted
before integration. The second partition is applied only after
the $y$ integration. We use this reduction when $l+1\le j_0$
and in part of the range $l+1>j_0$. In the former case the
refinement, if used, leaves the entire difference intact
since $I\times J_{l+1}$ is high whenever $q<l+1\le j_0$.

\subsection{A common majorant on a run}
\label{rb-sec}
For each top the run consists of the descendants on which the same first cube remains selected.
Let $S=I\times J_0$ be a maximal run rectangle, $j_0=\log_2\ell(J_0)$,
$h=\log_2\ell(I)$, $s=i-h\ge0$ and $t=l-q$. Consider
$l+1\le j_0$ and write $t_+=\max(t,0)$.
Let $\mathcal D_S$ contain all the dyadic $Q\subseteq J_0$
on which $I$ remains the selected cube in $x$. This family
contains $J_0$, and with each $Q$ it contains all the ancestors up
to $J_0$. Initially stop at a finite bottom generation. Put
$u_Q=\ii_{I\times Q}D_q^y f$ for $\ell(Q)=2^q$ and
$b_Q=u_Q-\ii_I\av_I^x u_Q$. For a partition of any subfamily
of the eligible $Q$'s into classes indexed by $A$, let
\[
 H_{S,A}(z,y,\theta)=\sum_{Q\text{ in class } A} B_{q+t}^\theta b_Q(z,y).
\]
Here $B_l^\theta$ denotes the annular operator in $y$, including the
high pass, with angular function $2^{-C_0k} W_k(\theta,\phi)$
bounded by one.

There is a nonnegative $F_S(z,y)$ independent of $\theta$ and the
partition such that, uniformly in $\theta$,
\begin{align}
 \iint F_S&\lesssim 2^{mt_+}(|S|+\mathcal E_S),&
 \iint\frac{\sum_A|H_{S,A}(z,y,\theta)|^2}
                  {F_S(z,y)}\,dz\,dy&\lesssim\mathcal E_S ,
 \label{rb-est}
\end{align}
where quotients with zero numerator and denominator are zero and
\[
 \mathcal E_S=
 \sum_{Q\in\mathcal D_S}\int_{I\times Q}
       \big(L(E_{q-1}^yf)-L(E_q^yf)\big),\qquad
 L(v)=(1+v)\log(1+v)-v .
\]
In particular $\sum_S\mathcal E_S\lesssim M_f$, since each
increment integrated over $I\times Q$ is nonnegative by Jensen's
inequality on $Q$ and, for each $q$, the $I\times Q$
arising at that generation are disjoint. This follows exactly
as in Lemma~\ref{uni-entropy}.

To prove \eqref{rb-est} start with $u_Q$ in place of $b_Q$.
At fixed $z\in I$ put
\[
 A_Q(z)=1+\av_Q^y f(z,\cdot),\qquad
 F^0_S(z,y)=\sup_{Q\in\mathcal D_S}
       A_Q(z)\ii_{C 2^{t_+}Q}(y),
\]
taking the function to be zero for $z\notin I$. Choose $C$ large
enough that these dilated cubes enclose the outputs of the
corresponding annuli, including the smoothing.
The averages $A_Q$ are those of a terminal function $v$
on $J_0$, obtained by taking $1+E_{q-1}^yf$ on each child where
the run stops, including children at the finite bottom.
Write $a=A_{J_0}$. For $u>a$, the maximal cubes with $A_Q>u$
are disjoint, and their total measure is at most
$2u^{-1}\int_{\{v>u/2\}}v$. The union of the dilates of all cubes
with $A_Q>u$ has at most $C'2^{mt_+}$ times this measure, since
dilating by a fixed factor preserves containment. Integrate the
distribution bound for $u>a$, using the dilated top for $u\le a$.
This yields
\[
 \int F_S^0(z,y)\,dy
 \lesssim 2^{mt_+}\left(a|J_0|+\int_{J_0} v\log(v/a)\right).
\]
Indeed $\int_{J_0} v\log^+(v/a)$ differs from the signed entropy
by at most $a|J_0|/e$. The signed entropy telescopes over the
run, as $\int_{J_0}v=a|J_0|$. Its integral over $I$ is $\mathcal E_S$.
The initial mass is at most $C|S|$ because the $x$ parent
of $I$ crossed with $J_0$ is not high.

For the second estimate let $H^0_{S,A}$ denote the functions formed
with $u_Q$. At every fixed $z,\theta$, we have the bound
\begin{equation}\label{rb-sq}
 \sum_A\left\|\sum_{Q\text{ in class }A}
       e_Q B^\theta_{q+t} u_Q(z,\cdot)\right\|_2^2
 \lesssim\sum_{Q\in\mathcal D_S}|e_Q|^2
                      \|u_Q(z,\cdot)\|_2^2
\end{equation}
for arbitrary scalar coefficients $e_Q=e_Q(z)$. For each $q,A$
the combined input at $q$ remains a martingale difference. Insert
$P_{q+v}^y$ as in \eqref{uni-lp}. For fixed $v$ the output supports
in frequency have bounded overlap as $q$ varies, and
$B^\theta_{q+t}$ has uniformly bounded multiplier. Sum the resulting
geometric factor $2^{-|v|/2}$, using disjointness within each
generation and the partition in $A$. This proves \eqref{rb-sq}.
On $0<F^0_S\le 2^d$ we may insert
$e_Q=\ii_{\{A_Q\le2^d\}}$ without changing the output.
Summing \eqref{rb-sq} with weights $2^{1-d}$ for $d\ge0$ gives
\[
 \iint\frac{\sum_A |H^0_{S,A}|^2}{F_S^0}
 \lesssim \sum_{Q\in\mathcal D_S}\int_{I\times Q}
                  \frac{|D_q^yf|^2}{1+E_q^yf}
 \lesssim \mathcal E_S .
\]
Finally $H_{S,A}=H^0_{S,A}-\ii_I\av_I^xH^0_{S,A}$.
Take $F_S=F_S^0+\ii_I\av_I^xF_S^0$ and apply weighted
Cauchy--Schwarz to the average. This proves \eqref{rb-est}.

\subsection{The estimate for the two partitions}
Assume the selected tops satisfy Lemma~\ref{run-pack}.
For each $S$ and $y$ let $e_{S,b}(y)\in\{0,1\}$ be arbitrary
measurable selectors with $\sum_b e_{S,b}(y)\le1$. In particular
the class $A$ above can be prescribed by a dyadic interval in
the label $d$ of the individual source rectangle, and the label
$b$ can be a dyadic interval containing the rank $p_I(y)$ of
the enlarged $x$ cube. No constancy of $e_{S,b}$ on small $y$
cubes is needed. Put
\[
 U_{S,A}=\sum_{Q\text{ in class }A} A_{h+s,q+t} b_Q,\qquad
 \mathcal U=
 \left(\sum_{A,b}\left|\sum_S e_{S,b}(y)U_{S,A}\right|^2\right)^{1/2}.
\]
We prove, for some $c>0$, the pointwise majorization
\begin{equation}\label{rb-array-est}
 \mathcal U\le U_1+U_2,\qquad
 \|U_j\|_j\lesssim 2^{C_0k-c(s+|t|+Dk)}M_f^{1/j},
 \quad j=1,2 .
\end{equation}
Throughout the proof polynomial factors in $1+s+|t|$ are absorbed
by reducing the final positive exponent.

First, measuring each top separately, we have
\begin{equation}\label{rb-isolated}
 \sum_{S,A}\|U_{S,A}\|_2^2
 \lesssim 2^{2C_0k-ns-2c_1(Dk+|t|)} M_f .
\end{equation}
In the notation of Proposition~\ref{uni-fixed}, apply $C_{h+s}^\phi$
to $b_Q$ before the $y$ integration. For fixed $y\in Q$ its
absolute value is bounded by
\[
 C2^{C_0k-ns}a_{I,q}(y)\,\ii_{I_s^*}(x),
\]
where $I_s^*$ is a concentric dilation of $I$ of side
$C 2^s\ell(I)$. This follows from the absolute size of the
$x$ kernel. Thus before $y$ integration the squared norm is at
most $C2^{2C_0k-ns}|I|\int_Q a_{I,q}^2$. At fixed $S,A,q$ these
outputs have disjoint $y$ supports and their sum is a martingale
difference. Inserting $P_{q+v}^y$ and using the directional multiplier
estimate in Proposition~\ref{uni-fixed} gives the norm factor
$C2^{-c_2(Dk+|t-v|)}2^{-|v|/2}$. For fixed $v$ the frequencies have
bounded overlap in $q$. Sum in $v$, then use Lemma~\ref{uni-entropy}
and the disjoint partition into classes to get \eqref{rb-isolated}.

Write $J_0^*$ for a fixed large concentric dilation of $J_0$.
All these outputs are supported in $I_s^*\times J_0^*$ because
$q+t+1\le j_0$. If $s\le C_1(Dk+|t|)$, where $C_1$ is a fixed
constant to be chosen, the triangle inequality followed by
Cauchy--Schwarz gives
\[
 \|\mathcal U\|_1\le
 \sum_S\left\|\left(\sum_A |U_{S,A}|^2\right)^{1/2}\right\|_1
 \le\left(\sum_S |I_s^*\times J_0^*|\right)^{1/2}
      \left(\sum_{S,A}\|U_{S,A}\|_2^2\right)^{1/2}.
\]
The first factor is at most $C2^{ns/2}(1+s+|t|)^C M_f^{1/2}$
by Lemma~\ref{run-pack}. The factor $2^{ns/2}$ cancels, proving
\eqref{rb-array-est} with $U_2=0$ in this case.

Suppose now $s>C_1(Dk+|t|)$. Choose $\delta>0$ smaller than one
quarter of the decay exponent of Lemma~\ref{bm-micro}.
For each top discard the $y$ set
\[
 Z_S=\{y:\av_I^x F_S(\cdot,y)>2^{\delta s}\}.
\]
The same Cauchy--Schwarz argument, with $J_0^*$ replaced by
$Z_S\cap J_0^*$, estimates the discarded part of the array.
Indeed, \eqref{rb-est} and the packing of the tops give
\[
 \sum_S |I_s^*|\,|Z_S|
 \lesssim 2^{ns-\delta s}\sum_S\iint F_S
 \lesssim 2^{ns-\delta s+mt_+}(1+s+|t|)^C M_f .
\]
With \eqref{rb-isolated} this yields the required $L^1$ bound
when $C_1$ is chosen so that $mt_+\le\delta s/2$.

To estimate the rest, write $\mathbf H_S=(H_{S,A})_A$ with its
Euclidean norm. Its integral over $I$ is zero at each $y,\theta$,
and it vanishes outside $I\times J_0^*$ in the spatial variables.
The original vector $(U_{S,A})_A$ is exactly the annular integration
in $x$ at radius $2^{h+s}$ of $\mathbf H_S$ in the sense of
Lemma~\ref{bm-micro}, including its $x$ high pass and the factor
$2^{C_0 k}$. Split $\mathbf H_S$ on the set
$\{|\mathbf H_S|>2^{\delta s}F_S\}$ and its complement. Subtract
the $x$ average on $I$ from each part. The two differences still
sum to $\mathbf H_S$. The larger part before subtraction satisfies
\[
 \sum_S\iiint_{\{|\mathbf H_S|>2^{\delta s}F_S\}}
   |\mathbf H_S|\,dz\,dy\,d\sigma_n(\theta)
 \lesssim 2^{-\delta s}\sum_S\mathcal E_S
 \lesssim 2^{-\delta s}M_f
\]
by \eqref{rb-est}. The subtraction costs at most a factor two in
this norm. Taking absolute values in the single $x$ annulus and
using the $L^1$ bound for its high pass thus contributes at most
$C2^{C_0k-\delta s}M_f$ to $L^1$ of the array.

The smaller part after subtraction, on $Z_S^c$, has an angularly
independent envelope
\[
 2^{\delta s}\ii_{I\times J_0^*}
       \big(F_S+\av_I^x F_S\big)\ii_{Z_S^c}(y).
\]
Its $x$ average on $I$ is at most $2^{1+2\delta s}\ii_{J_0^*}$.
Multiplication by the selectors $(e_{S,b}(y))_b$ preserves the
spatial cancellation in $x$ and does not increase the Euclidean
norm. Apply Lemma~\ref{bm-micro} in each $x$ slice with values in
the Hilbert space indexed by $(A,b)$. The positive estimates use the triangle inequality for this norm,
and the cone overlap argument uses Hilbert-space Plancherel.
Since the lemma permits repetitions of $I$, the remaining
$L^2$ norm of the array is bounded by
\[
 C 2^{C_0 k-c_0s+2\delta s}
       \left\|\sum_{S=I\times J_0}\ii_{I\times J_0^*}\right\|_2
 \lesssim
 2^{C_0 k-c_0s+2\delta s}(1+s+|t|)^C M_f^{1/2}.
\]
For the last step use duality with $M_y$ to remove the fixed
dilation of $J_0$, then Lemma~\ref{run-pack}. Our choice of
$\delta$ proves \eqref{rb-array-est}.

\subsection{Across the top with a short second offset}
Suppose $l+1>j_0$. Then $t\ge0$. We handle $t\le s$ or
$t\le Kk$ here, where $K$ will be fixed independently of $D$.
In \eqref{rn-array} we can use the first-variable microlocal
estimate once more. At a fixed $y$ the input on $I$ before
the first annulus is applied has mean zero in the first variable
and an envelope with average at most
\[
 C2^{C_0k}\frac{|J_q|}{|J_{l+1}|}\ii_{C J_{l+1}}(y).
\]
Indeed the second kernel at fixed first direction is bounded by
$C2^{C_0k}/|J_{l+1}|$, and $\int |B_{I,J_q}|\lesssim |I\times J_q|$
by the low parent of $I$. Apply Lemma~\ref{bm-micro} for every
$a,b$ and add the squares. At each $y$ the selectors partition
the inputs, so positivity of the envelopes bounds the resulting
$L^2$ norm by
\[
 C2^{C_0k-cs}
 \left\|\sum_{I,J_q}
 \frac{|J_q|}{|J_{l+1}|}\ii_{I\times C J_{l+1}}\right\|_2
 \lesssim (1+s+t)^A2^{C_0k-cs} M_f^{1/2}.
\]
For $s=0$ use the positive ball bound. The last inequality
uses duality with $M_y$ and Lemma~\ref{run-pack}, since the
sum of $\ii_{I\times J_q}$ is at most $t+1$ times the sum of
the top indicators. This suffices for $s>K_1 k$ and
$t\le\max(s,Kk)$ with $K_1$ large.

For $s\le K_1k$ and $t\le\max(s,Kk)$ dispense with both partitions.
Over each top the output support has volume at most
$C2^{ns+mt}|I\times J_0|$ and there are at most $t+1$
generations of $J_q$. At each fixed generation use the whole
top as one group, summing all its $J_q$ before applying
Cauchy--Schwarz. The group estimate follows from
Remark~\ref{fixed-subfamily}, with the energy of that group.
Since both cutoff tests are constant in the group, summing the
individual $L^1$ bounds yields a bound for the double maximum of
\[
 C(1+s+t)^A2^{(ns+mt)/2+C_0k-cDk} M_f.
\]
After the choices of $K,K_1$ the integer $D$ can be taken large
enough to sum this estimate. The constants $c$ used here and
in \eqref{rn-first} are independent of $K,K_1,D$.

We treat the remaining range $l+1>j_0$, $t>s$, $t>Kk$ in the
next two subsections, where $\eps=1$ is sufficient. There we
use the original maximal sums directly, without rank partitions.

\subsection{The averaged part when the second annulus reaches beyond the top}
\label{lg-sec}
Fix $s=i-h\ge0$, $t=l-q>\eps s$ for fixed $\eps>0$, and $t>Kk$. Here $I$ denotes
the selected $x$ cube of side $2^h$ in the unilateral decomposition,
and $I\times J_{\rm top}$ is its maximal run rectangle with
$\ell(J_{\rm top})=2^{j_{\rm top}}$. Consider the terms with
$l+1>j_{\rm top}$, retaining any subfamily of the eligible
$I\times J_q$. For the following estimates take only those tops
meeting the packing condition of Lemma~\ref{run-pack}. All source
selections are made by whole $I\times J_q$.

On each such rectangle the product $I\times J_{l+1}$ is not high,
where $J_{l+1}$ is the ancestor of $J_q$. Choose the maximal
$P\subset I$ such that $P\times J_{l+1}$ is high. Split
\[
 b_{I,q}=G_{I,q}+
  \sum_P \ii_{P\times J_q}
              \big(D_q^y f-\av_P^x D_q^y f\big)
 \qquad\text{on } I\times J_q .
\]
For a fixed $I,q$ this formula defines $G_{I,q}$ on all
retained $J_q$'s, with zero elsewhere. Equivalently, on the
selected $P$'s the function $G_{I,q}$ is the $x$ average
of $b_{I,q}$, and off them it equals $b_{I,q}$. The averaging
preserves the $y$ martingale difference at generation $q$,
since all the choices are constant on $J_q$. Also
$\av_I^x |G_{I,q}|\le a_{I,q}$.

Off the $P$'s one has $E_{l+1}^yf\le2$ almost everywhere.
On a selected $P$, $\av_P^x E_{l+1}^yf\le 2^{n+1}$ by
maximality. Positivity gives
$|D_q^y f|\lesssim 2^{m(t+1)}E_{l+1}^yf$.
Since $\av_I^x |D_q^y f|\lesssim 1$ on $J_q$ by the
non-high parent condition at $I\times J_q$, it follows that
\[
 \|G_{I,q}\|_\infty\lesssim 2^{m(t+1)},\qquad
 \|G_{I,q}\ii_{J_q}\|_1\lesssim |I\times J_q|.
\]
There are at most $t+1$ possible values of $q$ per top, since
$q\le j_{\rm top}<q+t+1$. By the packing of the tops we obtain
\begin{equation}\label{lg-sq}
 \sum_{I,q}\|G_{I,q}\|_2^2
 \lesssim 2^{m(t+1)}\sum_{I,q}\|G_{I,q}\|_1
 \lesssim 2^{m(t+1)}(1+t)^A M_f
\end{equation}
for a fixed exponent $A$.

We claim that the contribution of the $G_{I,q}$ satisfies
\begin{equation}\label{lg-goal}
 \left\|\sup_{N,M}\left|
   \sum_{i\ge N,\,q+t\ge M} A_{i,q+t} G_{i,q}^{\rm sum}
   \right|\right\|_2
 \lesssim 2^{C_0 k-c(Dk+t)} M_f^{1/2},\qquad
 G_{i,q}^{\rm sum}=\sum_{I:\,h(I)=i-s}G_{I,q}.
\end{equation}
As before constants in the exponents may be decreased to absorb
fixed polynomial factors.

We recall the elementary maximal inequality for rectangular
frequency supports. If $v_{i,q}$ have Fourier supports where
$|\xi|\asymp2^{u-i}$ and $|\zeta|\asymp2^{-q-v}$ for fixed $u,v$,
then
\begin{equation}\label{lg-rect}
 \left\|\sup_{N,L}\left|\sum_{i\ge N,\,q\ge L}v_{i,q}\right|
                 \right\|_2
 \lesssim \left(\sum_{i,q}\|v_{i,q}\|_2^2\right)^{1/2}.
\end{equation}
Indeed, on each frequency band the tail selector in $i$ is a
smooth low pass at $2^{u-N}$ plus an error supported on
$|i-N|\le C$. The selector in $q$ has the same representation at
$2^{-L-v}$. The product of the two low passes is dominated by
$C M_xM_y$ applied to the full sum, whose $L^2$ norm is controlled
by Plancherel and bounded overlap. For the error in $i$ alone
fix $i-N$, take the supremum of the $y$ low passes by $M_y$,
and sum squares in $i$ using the bounded $L^2$ norms of the
$x$ error multipliers and orthogonality up to bounded overlap
in $q$. The other single error is symmetric. For the product of
both errors fix the two offsets and sum squares in both indices.
This proves \eqref{lg-rect} with constants independent of $u,v$.

Insert smooth Littlewood--Paley projections $P_{i-u}^x,P_{q+v}^y$
as in \eqref{uni-lp}. For each $i,q$ set
$F_{i,q}(x,y,\phi)=C_i^\phi G_{i,q}^{\rm sum}$ with $C_i^\phi$
as in the proof of Proposition~\ref{uni-fixed}. Uniformly in $s$ we have
\[
 \sum_{i,q}\|F_{i,q}\|_2^2\lesssim 2^{2C_0k} M_f .
\]
The absolute $x$ kernel, with smoothing included,
is at most $C2^{C_0k}2^{-ni}\ii_{\{|x|\le C2^i\}}$.
Since $2^{i-s}\le2^i$, moving the average to each entire
source cube bounds the output by a constant times
$2^{C_0k}M_x(\sum_{I:\,h(I)=i-s}a_{I,q}\ii_I)$.
Apply the $L^2$ maximal theorem, disjointness at fixed $i,q$
and Lemma~\ref{uni-entropy}. Each $F_{i,q}$ is a martingale
difference at $q$. The $y$ multiplier bound and \eqref{uni-lp}
therefore give, for every $u,v$,
\begin{align*}
 &\left(\sum_{i,q}
   \|P_{i-u}^x P_{q+v}^y A_{i,q+t}G_{i,q}^{\rm sum}\|_2^2
 \right)^{1/2}\\
 &\hspace{15mm}\lesssim
  2^{C_0k-c_2(Dk+|t-v|)}\,2^{-|v|/2} M_f^{1/2}.
\end{align*}
Apply \eqref{lg-rect} and sum in $v$ and in
$|u|\le C_1(t+Dk)$. This gives the right side of
\eqref{lg-goal}, with a smaller positive $c$.

For the remaining $u$, use instead the elementary multiplier bound
\[
 |\widehat{A}_{i,q+t}(\xi,\zeta)|
 \lesssim 2^{C_0k}\,2^{-|u|/2},
 \qquad |\xi|\asymp 2^{u-i},
\]
where $\widehat A$ denotes the multiplier of the annular operator.
For $u<0$ this follows from the $x$ high pass. For $u\ge0$
integrate $|\widehat\gamma(2^i\xi\cdot\theta)|$ over $\theta$,
splitting at $|\xi'\cdot\theta|=2^{-u/2}$, and use the uniform
bounds for the other factors. Plancherel, \eqref{uni-lp} for
$G_{i,q}^{\rm sum}$, and \eqref{lg-sq} now yield
\begin{align*}
 &\left(\sum_{i,q}
   \|P_{i-u}^x P_{q+v}^y A_{i,q+t}G_{i,q}^{\rm sum}\|_2^2
 \right)^{1/2}\\
 &\hspace{12mm}\lesssim
  2^{C_0k-(|u|+|v|)/2+m(t+1)/2}(1+t)^{A/2}M_f^{1/2}.
\end{align*}
Here the $I$'s in $G_{i,q}^{\rm sum}$ are disjoint in $x$.
Use \eqref{lg-rect} again. For $C_1>2m+10$ the sum in
$v$ and $|u|>C_1(t+Dk)$ gives \eqref{lg-goal}. Finally
$s<t/\eps$ leaves at most $1+t/\eps$ choices of $s$, absorbed by the decay
after summing over $t>Kk$ and taking $D,K$ sufficiently large.

\subsection{The extra stopping cubes near the top of a run}
\label{lb-sec}

We estimate the part on the extra stopping cubes when
\[
 t=l-q>\eps s,\qquad s=i-h(I)\ge0,\qquad t>Kk,
\]
with $\eps>0$ fixed. Write $Q$ for a cube of generation $q$ on
which $I$ is selected in the first stopping decomposition, and
$J_{\rm top}$ for the top of its run in the second variable. Fix
$a=\log_2(\ell(J_{\rm top})/\ell(Q))$ in the range $0\le a\le t$
corresponding to $l+1>j_{\rm top}$. Use the rectangles
\[
 R=A\times J,\qquad A=I^{(s+1)},\qquad J=Q^{(t+1)},
\]
where the superscript denotes a dyadic ancestor. Thus $A,J$ have
generations $i+1,l+1$, respectively. Retain only rectangles meeting
\eqref{ag-low}, and only terms whose possible outputs meet
$\Lambda^c$. The others vanish at the points under consideration.

Let $P$ range over the maximal cubes with $P\times J$ high which
meet $I$. They are strictly contained in $I$, since the run ends
before generation $l+1$. The summands on
the extra cubes are
\begin{equation}\label{lb-input}
 b_{R,P,Q}=\ii_{P\times Q}
       \big(D_q^yf-\av_P^x D_q^y f\big).
\end{equation}
Subtracting the average on $I$ beforehand gives the same expression.
The choice of $P$ is constant throughout $Q$, so both spatial
cancellations hold. Furthermore
\begin{equation}\label{lb-mass}
 \|b_{R,P,Q}\|_1\le 4\int_{P\times Q}f
\end{equation}
by integrating the two nonnegative conditional averages defining
$D_q^yf$ on $Q$.

We apply Proposition~\ref{bm-prop} with depths
\[
 r=\log_2\big(\ell(A)/\ell(P)\big)\ge s+1,\qquad t+1,
\]
first fixing $r$. Each $P,Q$ determines $I$ at the prescribed generation. We can
therefore combine contributions on a common $R$ without repetition.
The annular radii are half the two side lengths of $R$.

At fixed $I$ the source cubes $Q$ are disjoint. In fact their run
tops are disjoint for this $I$ and the distance $a$ is fixed.
Put $Z=\sum_{I,Q}\ii_{I\times Q}$, counting each occupied
$I\times Q$ once. Within each top the cubes $Q$ are disjoint,
and Lemma~\ref{run-pack} applied to the retained run tops gives
\begin{equation}\label{lb-runbound}
 \|Z\|_1+\|Z\|_2^2\lesssim_\eps (1+t)^{C'} M_f .
\end{equation}
Indeed the possible output lies in a fixed dilation of
$2^s I\times 2^{\max(t-a,0)}J_{\rm top}$, and the two enlargement
exponents are at most $(1+\eps^{-1})t$. Here $C'$ denotes a
fixed power.

First estimate $Y$ in Proposition~\ref{bm-prop}.
For fixed $I,Q$ the cubes $P$ are disjoint. Since the parent of
$I$ crossed with $Q$ is not high, \eqref{lb-mass} yields
$\sum_{P\subseteq I}\|b_{R,P,Q}\|_1\lesssim |I\times Q|$.
For a nonnegative test function $H$ this implies
\[
 \int Y H \lesssim \sum_{I,Q}|I\times Q|\,\av_{A\times Q} H
 \lesssim \int Z M_x H .
\]
Use $H=1$ and then $L^2$ duality with \eqref{lb-runbound}
to obtain the two required estimates for $Y$.

For $X$ use \eqref{fp-carl}--\eqref{fp-dual} with $A$ in place
of the first side of $R$. For fixed $P$, its ancestors $A$ and
$I$ are determined by $r,s$. The source cubes $Q$ in all the weights
\[
 w_{P,J}=\frac{1}{|P|\,|J|}\sum_Q\|b_{R,P,Q}\|_1
\]
are disjoint as $J$ varies, by the fixed distance from the run
top and the fact that $Q$ determines $J$. Therefore, for each
qualifying $J_0$,
\[
 \sum_{J\subseteq J_0} w_{P,J}|J|
 \le \frac{4}{|P|}\int_{P\times J_0} f\lesssim |J_0|,
\]
using that the parent of $P$ crossed with $J_0$ is not high.
The proof of \eqref{fp-dual} now applies, since $P\times J$
is high and $A\times J$ satisfies \eqref{ag-low}.
It gives $\int X H\lesssim r\int_O M_y H$, proving
\eqref{bm-pack} with a fixed polynomial in $1+\max(r,t+1)$.

For the support estimate in the first coordinate the same
replacement by $G_{A,J}$ as in Section~\ref{fp-sec} gives
\[
 \sum_i |E_{i+1}^x|\lesssim 2^{nr} r |O|.
\]
It uses only that each occupied $A\times J$ has some high
$P\times J$ with $\ell(P)=2^{-r}\ell(A)$ and satisfies
\eqref{ag-low}. For the other support estimate it suffices to
use the total volume. Each occupied $R$ has a source $I\times Q$
and each such source determines $R$. Thus
\[
 \sum_l |E_{l+1}^y|\lesssim \sum_R|R|
 \le 2^{n(s+1)+m(t+1)} \|Z\|_1
 \lesssim_\eps 2^{C_\eps(t+1)}(1+t)^{C'}M_f ,
\]
where $C_\eps=m+n(1+\eps^{-1})$. This is admissible in
\eqref{bm-marg} with the modification of Remark~\ref{bm-flex},
taking $C_2=C_\eps$.

Consequently the two majorants in \eqref{bm-result} have norms at
most $C2^{C_0 k-c_\eps\max(r,t+1)}M_f$ and
$C2^{C_0 k-c_\eps\max(r,t+1)}M_f^{1/2}$, respectively, in $L^1$ and
$L^2$. The number of possible $s,a$ for each $t$ is
$O_\eps((1+t)^2)$. Summing in $r\ge s+1$ and then in $t>Kk$,
with $K$ sufficiently large depending on $\eps$, leaves bounds
$C2^{-c'k}M_f$ and $C2^{-c'k}M_f^{1/2}$ for some $c'>0$.
In the interchanged orientation the refined expression
\eqref{ag-refine} already consists of differences of the form
\eqref{lb-input} after exchanging the spatial variables. The same
argument applies to that expression.

\section{Completion of the maximal estimate}\label{completion}
We give the summation and limiting arguments. All estimates for
the residual up to this point use only the size of the angular
blocks and the high passes in the two spatial variables.

\subsection{The complementary Haar coefficients}
Write $g=\sum_q g_q$ for the orthogonal sum in
Lemma~\ref{uni-entropy}. For this part we have
\[
 \left\|\sup_{N,M}\left|\sum_{i\ge N,l\ge M} A_{i,l}g\right|\right\|_2
 \lesssim 2^{C_0 k-cDk}\|g\|_2 .
\]
In fact insert the two frequency windows $2^i|\xi|\asymp 2^u$,
$2^l|\zeta|\asymp2^v$. The multiplier is bounded by
\[
 C2^{C_0k}\prod_{a=u,v}
 \big(\min(1,2^{a-Dk})\min(1,2^{-a/2})\big).
\]
This follows by taking absolute values after the two radial
Fourier integrations, then integrating independently in the two
angular variables, as in Proposition~\ref{uni-fixed}.
For fixed $u,v$ use \eqref{lg-rect} and bounded overlap of the
input windows. Summing the geometric bounds proves the assertion.

\subsection{Order of the constants and summation}
First fix $K$ large enough for the long ranges in
Sections~\ref{fp-sec} and~\ref{lb-sec}, with $\eps=1$ in the latter.
The constants in the microlocal estimates are uniform in the
smoothing ratios. Next take $K_1$ large enough in the short
second-offset estimate, and finally choose $D$ sufficiently large
in terms of $K,K_1,n,m,C_0$. The auxiliary constants in the earlier
smoothed comparison may now depend on this fixed $D$.
This order avoids any requirement that $D$ dominate a constant
which itself grows with $D$.

For clarity let $A_{i,l}^{(k)}$ indicate the angular index.
Off a common set of measure $O(M_f)$, namely $\Lambda$ and the
summable exceptions in Section~\ref{runs}, we have nonnegative
majorants $V_{1,k},V_{2,k}$ with
\[
 \sup_{N,M}\left|\sum_{i\ge N,l\ge M} A^{(k)}_{i,l}f\right|
 \le V_{1,k}+V_{2,k},\qquad
 \|V_{1,k}\|_1\lesssim k^2 M_f,\qquad
 \|V_{2,k}\|_2\lesssim M_f^{1/2}.
\]
Indeed the complementary coefficients have the preceding square
bound. On the high coefficients the first two classes in
Section~\ref{ag-sec} are estimated in the two orientations of
Section~\ref{runs}. For $l+1\le j_0$ use \eqref{rn-first}
and \eqref{rb-array-est}. For $l+1>j_0$ and $t\le\max(s,Kk)$
use the short second-offset estimates together with
\eqref{rn-first}. The remaining terms are covered by
\eqref{lg-goal} and Section~\ref{lb-sec}. All logarithmic factors
in $H$ are polynomial in the offsets and $Dk$ and are absorbed by
the exponential bounds. The third class uses \eqref{ag-short}
and Section~\ref{fp-sec}. The factor $k^2$ occurs only in the
absolute estimate for the short ranges of the third class.
Hence summing the majorants against $\beta_k/k^2$ and applying
Chebyshev proves the desired residual estimate
\begin{equation}\label{resgoal}
 \left|\left\{\sup_{N,M}\left|
 \sum_{k\in\mathcal K}\frac{\beta_k}{k^2}
 \sum_{i\ge N,l\ge M}A^{(k)}_{i,l} f\right|>1\right\}\right|
 \lesssim M_f .
\end{equation}

Here is one way to take the limits in this argument. First restrict
$i,l$ to finite intervals, without altering the uniform estimates.
For a fixed pair of annuli the high and low input expansions are
orthogonal sums of rectangular martingale differences in $L^2$.
For example, the second class combines for each $p,S$ the entire
orthogonal sum in \eqref{ag-refine}, and the third class combines
the sums on $P\times Q$ in \eqref{ag-cross}. All these projections
are onto disjoint sets of Haar coefficients. In this assertion the
decomposition at a given source rectangle may first be made on
the whole space by the predicates in Section~\ref{ag-sec}.
Take the two unilateral classes globally. For any high Haar
coefficient with indices $p,q$ the first class is selected by
$h(q)\le i$ and the second by $g(p)\le l$ and $q\le g(i+1)$.
These two classes are disjoint and each test is constant on its
Haar rectangle when restricted to high coefficients. The residual
high input therefore has a well-defined orthogonal expansion.
Its restriction to each contributing low $R$ equals
\eqref{ag-cross}. Its part on noncontributing rectangles at
generations $i+1,l+1$ gives zero off $\Lambda$ by support.
Thus one may exhaust the third class on those low rectangles alone.

Within each class exhaust the countable families by finite
collections of whole differences, with the offsets and
generations truncated. In \eqref{ag-refine} one can retain all
selected subcubes of $S$ together, splitting them further only
in Section~\ref{lb-sec}. The averaged part and the extra differences
in Section~\ref{lg-sec} are orthogonal projections within the
original difference on $I$. For fixed annuli all these limits
hold in $L^2$ before and after convolution. The retained run
families can be completed up to their tops when computing the
nonnegative entropy bounds. Uniform distribution estimates pass
to the limits by a subsequence and a fixed reduction in the level.
For finitely many cutoffs let the upper ends of the annular ranges
tend to infinity. For compactly supported inputs at every output
the supports bound both radial ranges above. Increasing finite
maxima then give \eqref{resgoal}. Splitting into nonnegative parts
and using fixed changes of the level extends the estimate to
complex bounded compactly supported data.
\subsection{Restoring the sharp radial cutoffs}
Write $\mathcal D_{N,M}$ for the product of the two smooth
dyadic tail cutoffs, with the original angular blocks and
weights $\beta_k/k^2$. By a product of cutoffs we mean multiplication
of the two radial factors in the integral. No factorization of
the angular function is assumed. For the $x$ cutoff the factor is
$\sum_{i\ge N}\eta(2^{-i}r)$, and likewise in $y$.
Write $\mathcal S^x,\mathcal S^y$ for spatial mollification of the
corresponding individual annuli, as in Section~\ref{reduce}.
On each annulus decompose the identity map on kernels as
\[
 1=\mathcal S^x+\mathcal S^y-\mathcal S^x\mathcal S^y
             +(1-\mathcal S^x)(1-\mathcal S^y).
\]
 The first three
contributions are bounded by Proposition~\ref{xs-prop} and
its transpose, with the second family smoothed for the third term.
The fourth term is precisely \eqref{resgoal}. This proves the
bound for $\sup_{N,M}|\mathcal D_{N,M} f|$.

Now fix $2^N\le\eps<2^{N+1}$, $2^M\le\delta<2^{M+1}$.
Subtract the dyadic cutoffs in the order $x,y$. The first
difference has the sharp $y$ cutoff and is bounded, up to a
fixed factor, by
\[
 \sum_{k\in\mathcal K}\frac{\beta_k}{k}
   \sup_N W^+_{k,N}(H_k^*),
 \qquad H_k^*=k^{-1}\sup_{\delta>0}|U_{k,\delta}f| .
\]
Indeed the difference of the radial multipliers is supported in
$[2^{N-1},2^{N+1}]$, where $\chi(2^{-N}r)\ge1$.
Use the positive operator $W^+_{k,N}$ of \eqref{outer-positive},
\eqref{innerest} and Proposition~\ref{tailouter}. For the second
difference the $x$ cutoff is dyadic. Interchange the variables
and use the same two propositions with the unsmoothed dyadic
inner maximum. This treats the two differences uniformly in
both radii.

For a test function and fixed positive radii the angular series
can be integrated term by term since the radial ranges are bounded
and $\sum_k\beta_k\|W_k\|_1/k^2<\infty$. Pass first to all angular
blocks in each finite rational maximum and then increase the finite
maxima. For $B_\Omega>0$ apply the normalized bound to
$\Omega/B_\Omega$ and $\kappa_{n,m}B_\Omega f/\lambda$, using
$\Phi(\kappa_{n,m}t)\lesssim_{n,m}\Phi(t)$. The case $B_\Omega=0$
is immediate. This proves
the maximal inequality of Theorem~\ref{mainmax} on test functions.

\subsection{Extension and convergence of the principal values}
Finally, if $\int\Phi(|f|)<\infty$, then $f\in L^1$. For a fixed
pair of positive cutoffs the absolute truncated kernel has
uniformly bounded integrals over translates of every fixed bounded
box. Indeed on each ray the intersection with the box has bounded
length, and each radial denominator is bounded below by its cutoff.
Fubini therefore gives absolute convergence almost everywhere
and continuity from $L^1$ to $L^1_{\rm loc}$ for each truncation.
On a common full measure set absolute convergence at rational
cutoffs gives continuity in both positive radii by domination.
Approximate $f$ by smooth compactly supported functions in $L^1$
with $\int\Phi(|f-f_j|)\to0$ using truncation and mollification.
Pass to an almost everywhere convergent subsequence for the
countably many rational truncations. Fatou's lemma and
$\Phi(u+v)\lesssim\Phi(u)+\Phi(v)$ give the asserted distribution
estimate for $T_\Omega^*$.
For example, for fixed $a>0$, the inequality
$\Phi(a|f_j|)\lesssim_a\Phi(|f|)+\Phi(|f_j-f|)$ gives uniform
integrability and control outside large balls. Thus
$\int\Phi(a|f_j|)\to\int\Phi(a|f|)$.

Let $\mathcal O f$ be the limit as $h\to 0$ of
\[
 \sup_{0<\eps,\eps',\delta,\delta'<h}
 |T_{\eps,\delta}f-T_{\eps',\delta'}f|.
\]
The supremum may be restricted to rational radii. Since
$\mathcal O f_j=0$, we have $\mathcal O f\le 2T_\Omega^*(f-f_j)$.
The maximal inequality gives $|\{\mathcal O f>a\}|=0$ for
every $a>0$ by letting $j\to\infty$. The Cauchy criterion now
gives joint convergence almost everywhere. The pointwise inequality
$|T_\Omega f|\le T_\Omega^* f$ proves the first inequality in
\eqref{mxtarget}. If also $f\in L^2$, take the same approximants
converging in $L^2$. By the strong bounds for the two operators
\cite{AAP}, the principal values of the approximants converge in
$L^2$ to the $L^2$ extension. Their almost everywhere limits along
a subsequence agree with $T_\Omega f$ by \eqref{mxtarget}. This
completes the proof of Theorem~\ref{mainmax}.

\section{Limiting distributions and sharpness}\label{sec:limit}
We restore the operators in \eqref{mxop} with ordinary Lebesgue measure.
Until we extend the limit formulas by density, take $f\in C_c^\infty$
and assume only angular integrability and \eqref{can}.
\subsection{A bound for caps at different scales}
Write $B(\phi,h)$ for the cap of Euclidean radius $h$ centered at
$\phi$ on $\sph^{m-1}$. We use the same convention on $\sph^{n-1}$.

\begin{lemma}\label{mxcap}
For any finite positive measure $\nu$ on $\sph^{m-1}$, $A,c>0$ and
integer $k_0\ge0$,
\[
 \sum_{k\ge k_0}2^{mk}\,
 \sigma_m\{\phi:\nu(B(\phi,c2^{-k}))>A2^k\}
 \lesssim_{m,c} A^{-1}\nu(\sph^{m-1}).
\]
\end{lemma}
\begin{proof}
Denote the sets on the left by $E_k$. Only finitely many are nonempty.
Starting with the largest such $k$ and proceeding downwards, select a
maximal disjoint family of caps of radius $c2^{-k}$ centered in $E_k$
and disjoint from all previously selected caps. Write $N_k$ for the
number selected at level $k$. Each center in $E_k$ lies within
$2c2^{-k}$ of a selected center of level $\ell\ge k$. Since a cap of
radius $h$ has measure at most $C_m h^{m-1}$,
\[
 \sum_k 2^{mk}\sigma_m(E_k)
 \lesssim_{m,c}\sum_\ell N_\ell\sum_{k_0\le k\le\ell}2^k
 \lesssim\sum_\ell 2^\ell N_\ell
 \le A^{-1}\nu(\sph^{m-1}).
\]
The last inequality uses disjointness across all levels.
\end{proof}

\subsection{A bound uniform in the angular kernel}
Fix $R_0\ge1$ such that $\supp f\subset\{|z|,|w|\le R_0\}$ and
choose $R=2^{k_0}>4R_0$. Put $g=|\Omega|$. We claim that
\begin{equation}\label{mxunif}
 \limsup_{\lambda\to 0}
 \frac{\lambda D_f^*(\lambda)}{\log(1/\lambda)}
 \lesssim_f \|g\|_1 .
\end{equation}
All constants here may depend on the dimensions and the fixed support
radius. Write $x=r\theta$, $y=s\phi$. For $2^j\le r<2^{j+1}$,
$2^k\le s<2^{k+1}$ and $j,k\ge k_0$, polar coordinates in the two
integration variables give
\begin{equation}\label{mxshell}
 T_\Omega^*f(r\theta,s\phi)
 \lesssim_f 2^{-j-k}
 \int_{B(\theta,c2^{-j})\times B(\phi,c2^{-k})}g\ds .
\end{equation}
Indeed, the integration radii lie in $[r-R_0,r+R_0]$ and
$[s-R_0,s+R_0]$, whose logarithmic lengths are $O_f(2^{-j})$ and
$O_f(2^{-k})$. The directions belong to the indicated caps for
$c=4R_0$. Taking absolute values allows both cutoffs to be discarded.

For fixed $j,\theta$ let
$\nu_{j,\theta}(E)=\int_{B(\theta,c2^{-j})\times E}g\ds$.
By \eqref{mxshell}, a value above $\lambda$ requires
$\nu_{j,\theta}(B(\phi,c2^{-k}))>c_f\lambda 2^{j+k}$
for some $c_f>0$. Apply Lemma~\ref{mxcap} with
$A=c_f\lambda 2^j$. Integrating in $\theta$ shows that the level
set in this $r$-shell with $s\ge R$ has measure at most
\[
 C_f\frac{2^{(n-1)j}}{\lambda}
  \int_{\sph^{n-1}}\nu_{j,\theta}(\sph^{m-1})\,d\sigma_n(\theta)
 \lesssim_f \frac{\|g\|_1}{\lambda},
\]
where the last step follows by Fubini and the cap area bound.
For $g\ne0$, only $j$ with $2^j<C_f\|g\|_1/\lambda$ can occur.
Summing gives \eqref{mxunif} in the region $r,s\ge R$.

For $|x|<R$ and $2^k\le s<2^{k+1}$, $k\ge k_0$, first restrict
the integration radius $\rho$ in the first variable to $\rho<R+R_0$.
By \eqref{can} we may replace $f(x-\rho\alpha,w)$ by
$f(x-\rho\alpha,w)-f(x,w)$ at every retained radius. Its modulus
is at most $\rho\|\nabla_x f\|_\infty$. Applying the preceding polar
coordinate argument in the second variable gives
\[
 T_\Omega^*f(x,s\phi)\lesssim_f
 2^{-k}\int_{\sph^{n-1}\times B(\phi,c2^{-k})}g\ds .
\]
Lemma~\ref{mxcap} now bounds the measure in this strip by
$C_f\|g\|_1/\lambda$. The other strip follows by symmetry, and the
remaining bounded region contributes zero to the limit. This proves
\eqref{mxunif}. The same bound holds for the principal value, which
exists on test functions by separate cancellation and the mixed
first difference estimate $O_f(|u||v|)$ near the two singularities.

\subsection{The limit and its dependence on the input}
\begin{proof}[Proof of Theorem~\ref{mxlimit}]
First suppose that $\Omega$ is continuous. In the region $r,s\ge R$
write $z=x-u$ and $w=y-v$. After multiplication by $r^ns^m$, the
kernel tends uniformly on the support of $f$ and in the directions to
$\Omega(\theta,\phi)$ as $\min(r,s)\to\infty$. The first cutoff is
equivalent to
\[
 \theta\cdot z-\frac{|z|^2}{2r}<a,\qquad
 a=\frac{r^2-\eps^2}{2r}.
\]
As $\eps$ varies, $a$ ranges over $(-\infty,r/2)$, which includes
all relevant thresholds on the support. Replacing the left side by
$\theta\cdot z$ changes the integral of $f$ by $O_f(r^{-1})$ uniformly
in $a$, since the symmetric difference lies in a slab of width at
most $R_0^2/(2r)$. The second cutoff has the analogous bound.
Therefore
\[
 A_{r,s}(\theta,\phi):=r^ns^m T_\Omega^*f(r\theta,s\phi)
 \longrightarrow G(\theta,\phi):=|\Omega(\theta,\phi)|H_f(\theta,\phi)
\]
uniformly. For the principal value, the same argument without cuts
gives $G=|\Omega|\,|\int f|$ for the scaled absolute value.

Let $D_{\rm far}(\lambda)$ denote the level-set measure for either
operator in $r,s\ge R$, and put $L=\log(1/\lambda)$.
Choose $C$ larger than the uniform bound for $A_{r,s}$. With
$a=r^n$ and $t=\lambda r^ns^m$, polar coordinates give
\[
 \frac{\lambda D_{\rm far}(\lambda)}{L}
 =\frac{\kappa_{n,m}}{nm}\int_0^C
 \frac1L\int_{R^n}^{t/(\lambda R^m)}
 \sigma\{A_{a^{1/n},(t/(\lambda a))^{1/m}}>t\}\,\frac{da}{a}\,dt ,
\]
where an empty interval contributes zero. For fixed $t>0$ the
logarithmic length is $L+\log(t/R^{n+m})$ for small $\lambda$.
The portion with $\min(r,s)\le B$ has length at most
$(n+m)\log(B/R)$ for every fixed $B>R$. Thus at each continuity
point of $t\mapsto\sigma\{G>t\}$ the normalized inner integral tends
to $\sigma\{G>t\}$, by first taking $\lambda\to 0$ and then
$B\to\infty$. It is uniformly bounded for $0<t<C$ and $L\ge1$.
Dominated convergence and the strip estimates give the asserted
limits for continuous kernels.

For general $\Omega$ approximate it in $L^1$ by continuous kernels
$\Omega_i$ satisfying \eqref{can}. To do so, subtract both
partial averages from each continuous approximant and add back its
full average. Let $D,D_i,D_i'$ be the distributions for $\Omega$,
$\Omega_i$ and $\Omega-\Omega_i$, respectively, for either operator.
For $0<\eta<1$,
\[
 D_i((1+\eta)\lambda)-D_i'(\eta\lambda)
 \le D(\lambda)\le
 D_i((1-\eta)\lambda)+D_i'(\eta\lambda).
\]
After normalization the error has upper limit at most
$C_f\eta^{-1}\|\Omega-\Omega_i\|_1$ by \eqref{mxunif}.
The constants for $\Omega_i$ converge since $H_f\le\|f\|_1$.
Taking first the upper and lower limits as $\lambda\to 0$, then
$i\to\infty$ and finally $\eta\to 0$ proves both assertions on
test functions.

Now assume $B_\Omega<\infty$ and $\int\Phi(|f|)<\infty$. Use
the approximants $f_i$ from Section~\ref{completion}. The same
two distribution comparisons apply with $f_i$ and $f-f_i$ in
place of the approximating kernel and its error. For each fixed
$c>0$ and $\int\Phi(|g|)<\infty$,
\[
 \lim_{\lambda\to 0}\frac{\lambda}{\log(1/\lambda)}
      \int\Phi(c|g|/\lambda)=c\|g\|_1 .
\]
Indeed the normalized integrand tends to $c|g|$ and is dominated
by $C_c\Phi(|g|)$ for $0<\lambda<e^{-1}$. By \eqref{mxtarget}
the normalized error thus has upper limit at most
$C_{n,m}B_\Omega\|f-f_i\|_1/\eta$. Both coefficients converge,
since $|H_f-H_{f_i}|\le\|f-f_i\|_1$ uniformly. The two main
terms acquire factors $(1+\eta)^{-1}$ and $(1-\eta)^{-1}$,
respectively. Letting $i\to\infty$ and then $\eta\to 0$ proves
\eqref{pvexact} and \eqref{mxexact}.
\end{proof}

For an example in which the two limits differ, take
$\Omega(\theta,\phi)=\theta_1\phi_1$ and
$f(z,w)=(\rho(z)-\rho(z-4e_1))\tau(w)$, where $\rho,\tau$ are
nonnegative smooth functions of integral one supported in the
respective open unit balls. Then $\int f=0$, while $a=b=1$ gives
$H_f\ge1$ whenever $\theta_1>1/2$. Thus only the principal value
has zero coefficient in this example.

\begin{proof}[Proof of Corollary~\ref{necess}]
For a test function with nonzero integral, \eqref{pvexact}
implies $\lambda D_f(\lambda)\to\infty$ as $\lambda\to 0$.
Since $D_f^*\ge D_f$, neither operator is of weak type $(1,1)$.
In fact $H_f>0$ almost everywhere for every nonzero test function.
If $H_f(\theta,\phi)=0$, the pushforward of $f(z,w)\,dz\,dw$ under
$(z,w)\mapsto(\theta\cdot z,\phi\cdot w)$ vanishes, since it vanishes
on all lower rectangles. Hence $\widehat f(t\theta,u\phi)=0$ for all
$t,u\in\R$. A positive-measure set of such pairs would give a
positive-measure zero set of $\widehat f$ by polar coordinates.
Compact support makes $\widehat f$ real analytic, and it is
nonzero by Fourier inversion. The zero-set theorem for real analytic
functions \cite{Mityagin}, applied to $|\widehat f|^2$, excludes
this possibility. Consequently \eqref{mxexact} is strictly positive
whenever both $\Omega$ and $f$ are nonzero.

For the assertion about $\Psi$, fix a nonnegative test function
of integral one. By \eqref{pvexact}, for all sufficiently small
$\lambda>0$,
\[
 c_\Omega\lambda^{-1}\log(1/\lambda)
 \le D_f(\lambda)
 \le C_\Omega|\supp f|\Psi(\|f\|_\infty/\lambda).
\]
Putting $\lambda=\|f\|_\infty/t$ proves the required lower
bound for all large $t$. It also applies to the maximal truncation.
\end{proof}

\subsection{Sharpness of the angular assumption}
\begin{proof}[Proof of Theorem~\ref{optimal}]
The strong $L^p$ obstruction for angular exponents below $2$ was established
in \cite{AAP}. To test the distributional inequality \eqref{notweak},
we construct an angular series and evaluate its action on functions of
modulus at most one.
In this proof $\mathcal T_\Omega=\kappa_{n,m}^{-1}T_\Omega$.
We use large levels on inputs bounded by one, so that the logarithm
on the right of \eqref{notweak} contributes nothing. This is why
the small-level formulas do not prevent the counterexample.

For $d=n,m$ and $s\ge2$, let
\[
 A_{d,s}=\{\omega\in\sph^{d-1}:|\omega_1|\le e^{-s}\},\qquad
 q_{d,s}=\frac{\ii_{A_{d,s}}}{\sigma_d(A_{d,s})}-1 .
\]
These real even functions have mean zero and $L^1$ norm at most two. Set
$s_j=2^j$, $b_j=1/(j s_j^2)$ for $j\ge1$, and define
\[
 \Omega(\theta,\phi)=\sum_{j\ge1} b_j q_{n,s_j}(\theta)q_{m,s_j}(\phi).
\]
The series converges in $L^1$ and satisfies \eqref{can}. Write
$Q_j=q_{n,s_j}\otimes q_{m,s_j}$ and $B_*=\sum_j b_j$.
Since $\sigma_d(A_{d,s})\asymp_d e^{-s}$, each tensor has
$\|Q_j\|_1\le4$ and $\|Q_j\|_\infty\le C e^{2s_j}$.
For $0\le\alpha<2$, Jensen's inequality for the convex function
$\Phi_\alpha$ and weights $b_j/B_*$ yields
\begin{align*}
 \int_{\sph^{n-1}\times\sph^{m-1}}\Phi_\alpha(|\Omega|)\ds
 &\le\sum_{j\ge1}\frac{b_j}{B_*}
          \int_{\sph^{n-1}\times\sph^{m-1}} \Phi_\alpha(B_*|Q_j|)\ds\\
 &\lesssim_\alpha\sum_{j\ge1}b_j(1+s_j)^\alpha
 \lesssim_\alpha\sum_{j\ge1}\frac{2^{-j(2-\alpha)}}{j}<\infty .
\end{align*}

Take $0\le\chi_d\le1$ smooth, equal to one on the ball of radius two and supported
in the ball of radius three. Write $h_{d,R}(x)=e^{ix_1}\chi_d(x/R)$ with $R\ge
e^2$. In the probability convention, uniformly for $|x|\le R$ and $s\ge2$,
\begin{equation}\label{wave}
 e^{-ix_1}\mathcal T_{q_{d,s}}h_{d,R}(x)=\min(s,\log R)+O_d(1),
\end{equation}
where on the left $\mathcal T_{q_{d,s}}$ denotes the one-parameter operator with
normalized surface measure. In fact $R\le r\le4R$ contributes $O(1)$ by the $L^1$
bound, and larger radii give zero. Below $R$ the cutoff is one. By evenness and
cancellation the radial integral can be replaced by
\[
 \int_0^R(\cos(rt)-1)\frac{dr}{r}=-\log^+(R|t|)+O(1),
 \qquad t=\omega_1 .
\]
Split at $r|t|=1$ and integrate the oscillating tail by parts.
The density of $t$ is $c_d(1-t^2)^{(d-3)/2}$ by spherical coordinates.
Thus $|\log|t||$ is integrable and the spherical average of
$\log^+(R|t|)$ is $\log R+O_d(1)$. Conditional on $A_{d,s}$, the
variable $e^s t$ has uniformly bounded density on $[-1,1]$.
Writing $\mathbb E_{d,s}$ for this conditional average, we obtain
\[
 \left|\mathbb E_{d,s}\log^+(R|t|)-(\log R-s)_+\right|
 \le \mathbb E_{d,s}\big|\log|e^s t|\big|
 \le C_d\int_0^1|\log v|\,dv .
\]
The difference of the two averages gives \eqref{wave}.

Let $f_R=h_{n,R}\otimes h_{m,R}$. On $|x|,|y|\le R$, multiplying
\eqref{wave} in the two dimensions and absorbing the linear errors
into half the quadratic term gives
\[
 \operatorname{Re}\big(e^{-i(x_1+y_1)}\mathcal T_\Omega f_R\big)
 \ge \tfrac12\sum_{j\ge1} b_j\min(s_j,\log R)^2
 -C\sum_{j\ge1}b_j=:A_R .
\]
Termwise integration is valid for fixed $R$. Subtracting the untranslated
factor below radius one and using $\|\nabla h_{d,R}\|_\infty\lesssim1$
bounds each absolute radial integral by
$C\int_0^{4R}\min(r,1)\,dr/r$. Thus the series has the integrable
majorant in the angular variables obtained by summing
$C(1+\log R)^2b_j|q_{n,s_j}q_{m,s_j}|$.

The lower bound diverges since
\[
 \sum_{s_j\le\log R}b_j s_j^2
 =\sum_{1\le j\le\log_2(\log R)}\frac1j\longrightarrow\infty .
\]
The crucial point is that the two factors in \eqref{wave} contribute
the same truncated logarithm. Thus a single pair of oscillations
detects all belts with $s_j\le\log R$, with no cancellation among
their leading terms. Take $\lambda_R=\kappa_{n,m}A_R/2>1$ for large $R$.
Since $|f_R|\le1$ and its support has measure $O(R^{n+m})$,
\[
 |\{|T_\Omega f_R|>\lambda_R\}|\gtrsim R^{n+m},\qquad
 \int\Phi(|f_R|/\lambda_R)\lesssim R^{n+m}/\lambda_R .
\]
This contradicts \eqref{notweak} for every finite $C_\Omega$, even
after a fixed rescaling inside $\Phi$, since $\Phi(bt)\lesssim_b\Phi(t)$.
For real inputs the same contradiction follows by testing the real and
imaginary parts separately at level $\lambda_R/2$.
Since $D_f\le D_f^*$, the same kernel gives the asserted failure
for the maximal truncation.
\end{proof}

\begin{samepage}
\backheading{Declaration of AI use}
\noindent
The authors discussed their ideas with OpenAI's ChatGPT Astra
and used it to develop parts of the mathematical arguments,
explore potential counterexamples, and improve the language
of the manuscript. The authors take full responsibility for
the mathematical arguments and the final content of the manuscript.

\backheading{Acknowledgments}
\noindent This work was supported by the National Natural Science Foundation of China (12571109,12301115).
\end{samepage}

\par
\pdfbookmark[1]{References}{references}

\bigskip
\begingroup
\small

\noindent
\textsc{Jiecheng Chen}\\
Department of Mathematics, Zhejiang Normal University,
Jinhua 321004, Zhejiang, China\\
\textit{Email address:} \emailaddress{jcchen@zjnu.edu.cn}

\medskip

\noindent
\textsc{Shaoyong He}\\
Department of Mathematics, Huzhou Normal University,
Huzhou 313000, Zhejiang, China\\
\textit{Email address:} \emailaddress{hsyongmath@sina.com}

\medskip

\noindent
\textsc{Weitao Hu}\\
Department of Mathematics, Zhejiang Normal University,
Jinhua 321004, Zhejiang, China\\
\textit{Email address:} \emailaddress{huweitao@zjnu.edu.cn}

\endgroup

\end{document}